%% file: main.tex
\pdfoutput=1
\documentclass{tm-amsart-latex}
\usepackage{amscd,mathrsfs}

\crefname{question}{Question}{Questions}
\Crefname{question}{Question}{Questions}
\crefname{construction}{Construction}{Constructions}
\Crefname{construction}{Construction}{Constructions}
\hypersetup{colorlinks=true,linkcolor=cyan,filecolor=magenta,citecolor=cyan,urlcolor=blue}

\usepackage{csquotes}
\usepackage[
  backend=biber,
  style=alphabetic,
  sorting=nty,
  maxalphanames=4,
  maxbibnames=99
]{biblatex}
\begin{document}
\input{part1}

\input{part2}

\printbibliography[title={References}]
\end{document}

%% file: part1.tex
\title{On a question of Bhatt}

\author{Zhouhang Mao}
\address{Basque Center for Applied Mathematics, Alameda de Mazarredo 14, 48009 Bilbao, Spain}

\author{Shubhodip Mondal}
\address{Purdue University, Mathematical Sciences Bldg, 150 N University St, West Lafayette, IN 47907, USA}

\date{}

 \begin{abstract}
 Let $k$ be a field of characteristic zero. We discuss a family of examples of $k$-algebras $A$ which have vanishing cotangent complexes, but are not ind-\'etale over $k$. We explain applications of these examples to Hodge-completed derived de Rham cohomology, periodic cyclic homology, and Adams-completeness. As a counterpart, we also establish a comonadicity result for weakly phantom descendable functors and a descent result for maps of connective $\mathbb E_\infty$-rings under the weak phantom descendability assumption on $\pi_0$.
 \end{abstract}
\subjclass{14B25, 13B40, 16E40, 14F40, 19D55}
\maketitle

\section{Introduction}\label{sec:intro}
Let $k$ be a field of characteristic zero. In \cite{BhattCC}, Bhatt asked the following question:
 
\begin{question}\label{bhattq}
  Does there exist a $k$-algebra $A$ such that $L_{A/k}=0$, yet $A$ is not ind-\'etale over $k$?  
\end{question}
 
This question has been discussed by Morrow \cite[Question~C.3(ii)]{Morrow}, by Mukhopadhyay and Smith \cite[Section 4]{MS}, and by the second-named author and Mukhopadhyay \cite[Question~1.2]{MM}. In this note, we construct a family of
examples of $k$-algebras $A$ that answer this question in the affirmative. In fact, we prove the following:
 
\begin{theorem}\label{prop1}
    Let $k$ be a field of characteristic zero. Then there exists a non-reduced, local, ind-lci $k$-algebra $A$ such that $L_{A/{k}} =0$.
\end{theorem}
 
 \begin{remark}\label{motiv}
    The first example of a non-reduced algebra with vanishing cotangent complex was produced by the first-named author using ChatGPT and Rethlas, with explicit homotopies verifying the vanishing of the cotangent complex. This paper grew out of the second-named author's attempt to generalize the example to a broader family and to simplify several aspects of the construction.
\end{remark}{}
 
\begin{remark}
  Note that a non-reduced algebra cannot be ind-\'etale. Moreover, let $A$ be a reduced $\mathbb Q$-algebra such that $\Omega_{A/\mathbb Q}=0$. Then by \cite[Theorem~1.3]{MM}, the algebra $A$ is ind-\'etale over $\mathbb{Q}$. 
\end{remark}
 
 \begin{remark}
   The analogue of \cref{prop1} in characteristic $p$ was already known due to an example of Gabber and Bhatt \cite{BhattCC}.   
 \end{remark}{}
\begin{remark}\label{rem:local-residue}
    Note that any $k$-algebra $A$ such that $\Omega_{A/k}=0$ is integral over $k$ \cite[Corollary~2.9]{MM}. In particular, any $k$-algebra $A$ as in \Cref{prop1} is a zero-dimensional local ring. Consequently, its maximal ideal coincides with its nilradical, and its residue field is algebraic over $k$. If $k$ is algebraically closed, then $A_{\mathrm{red}}\simeq k$.
\end{remark}

\begin{remark}[Relation to nil-invariance of de Rham cohomology]\label{rem:nil-inv-dR}
  Let $S \to S''$ be a surjection of $\mathbb{Q}$-algebras with nilpotent kernel. Then the natural map $S=\widehat{\mathrm{dR}}_{S/S}\to \widehat{\mathrm{dR}}_{S''/S}$ from $S$ to the Hodge-completed derived de Rham cohomology $\widehat{\mathrm{dR}}_{S''/S}$ of $S''$ over $S$ is an equivalence. In fact, the conclusion holds for maps $f\colon S\to S''$ of animated $\mathbb Q$-algebras such that $\pi_0(f)\colon\pi_0(S)\to\pi_0(S'')$ is surjective with nilpotent kernel by \cite[Theorem~4.20]{Rienks2024}.\footnote{His proof applies when the base $\mathbb Q$-algebra $k$ is animated, as indicated in the paragraph preceding the theorem.} This conclusion fails if the kernel is only \emph{locally} nilpotent, even when $L_{S/\mathbb{Q}}=0$. Indeed, let $k:=\overline{\mathbb{Q}}$ be an algebraic closure of $\mathbb Q$, and let $A$ be as in \Cref{prop1}. By \Cref{rem:local-residue}, the canonical surjection $A\to k$ has locally nilpotent kernel. Moreover, $L_{A/\mathbb{Q}}=0$ by transitivity. As explained in \Cref{rem:HP-non-loc-nilp-inv}, the natural map \[ A\longrightarrow\widehat{\mathrm{dR}}_{k/A} \] identifies with the augmentation map $A\to k$, which is not an isomorphism.
\end{remark}{}

\begin{remark}[Relation to descendability]\label{rem:rel-desc}
  Let $f\colon S\to S''$ be a surjection of $\mathbb Q$-algebras. By \cite[Proposition~4.16]{Bhatt2012}, the canonical map $S\to\widehat{\mathrm{dR}}_{S''/S}$ is an equivalence if and only if $S$ is Adams-complete along $f$.\footnote{Adams-completeness of bounded-below modules gives rise to general nil-invariance of Hodge-completed derived de Rham cohomology. More precisely, let $k$ be an animated $\mathbb Q$-algebra, and $f\colon S\to S''$ a map of animated $k$-algebras such that $\pi_0(f)$ is surjective. Suppose that every bounded-below $S$-module is Adams-complete along $f$. Then the canonical map $\widehat{\mathrm{dR}}_{S/k}\to \widehat{\mathrm{dR}}_{S''/k}$ is an equivalence. One can see this using the Katz--Oda filtration and its properties established in \cite[Construction~3.12 \& Lemma~3.13]{Guo2020}.} This allows us to understand $f$-invariance of de Rham cohomology in the framework of Adams-completeness, where we do not require either surjectivity or the characteristic $0$ assumption. Surjective maps $g\colon R\to R''$ of rings with nilpotent kernel are descendable, and thus every $R$-module is Adams-complete along $g$. In fact, the definition of descendability itself involves nilpotence. In \Cref{ex:weak-phantom-desc-E-infty-rings}, we show that weakly phantom descendable maps of (nonconnective) $\mathbb E_\infty$-rings give rise to Adams-completeness. For connective $\mathbb E_\infty$-rings, weak phantom descendability on $\pi_0$ suffices for Adams-completeness of bounded-below modules (\Cref{cor:pi-0-weakly-phantom-desc-adams-cpl}).
\end{remark}
 
Now we outline the contents of this article. Gabber produced a non-reduced algebra $A$ such that $\Omega_{A/\mathbb{Q}}=0$ (see \cite[Theorem~2.2]{MS}). The basic idea of Gabber's example is to construct a sequence of ring homomorphisms $R_i \to R_{i+1}$ which induce the zero map on K\"ahler differentials and then to take the colimit $R_\infty:= \varinjlim_n R_n.$ Here, $R_{i+1}$ was built out of $R_i$, using certain special properties of $R_i$. As $R_0$, Gabber took the ring $\mathbb{Q}[[x,y]]/ (df/dx, df/dy)$, where $f= x^2y^2 + x^n+ y^n$ for $n \ge 5$ \cite[Lemma~2.4]{MS}. This ring is lci and finite dimensional over $\mathbb{Q}$. However, for $i>0$, the rings $R_i$ were not chosen to be of this form, and they were also not lci algebras. $R_\infty$ was not shown (or constructed) to have vanishing cotangent complex.

This article studies a general class of ``Milnor algebras'' (\Cref{maindef}) and relates their cotangent complexes and certain other algebraic features to the Hessian matrix. One of the key observations in this paper is to phrase the vanishing of the induced maps on the homology groups of cotangent complexes to a condition \emph{purely} in terms of K\"ahler differentials by using the fact that the Hessian matrix is symmetric. This is captured in \Cref{imp}. 
 
In \Cref{def1}, we introduce a class of ``Gabber--Milnor algebras''. For these algebras, the relevant algebraic questions can be conveniently translated into combinatorial terms. The ring $R_0$ considered by Gabber is an example of such a ring, hence the name. This translation is done in \Cref{sec:translation}.

In \Cref{sec:transfer}, we use a combinatorial construction developed with the assistance of Claude (see \Cref{d} and \Cref{consss}) to produce certain combinatorial ``transfer data''. One then translates these combinatorial constructions back to algebra and builds a sequence of maps between Gabber--Milnor algebras. These maps induce the zero map on homology of cotangent complexes and preserve certain nilpotent elements. By taking the colimit of this sequence, one obtains \Cref{prop1}. 
 
In \Cref{sec:desc}, we discuss invariance of Hodge-completed derived de Rham cohomology and periodic cyclic homology and relate it to Adams-completeness and comonadicity. As a ``negative'' result, \Cref{prop1} gives rise to the failure of this invariance for \emph{locally} nilpotent thickenings. As a ``positive'' result, we establish comonadicity results for weakly phantom descendable functors between dualizable presentable stable $\infty$-categories. We also establish descent for bounded-below modules along maps $f\colon R\to S$ of connective $\mathbb E_\infty$-rings such that $\pi_0(f)$ is weakly phantom descendable. We explain some consequences of these results.

\vspace{2mm}
 
\noindent
\textbf{AI Declaration:}
\Cref{d} and \Cref{consss} were developed with the assistance of Claude. Throughout the research process, the first-named author engaged in extensive mathematical discussions with AI tools, primarily OpenAI's ChatGPT and Codex. These tools were used to explore mathematical ideas, search the literature, and develop and critically examine arguments. The first-named author also used AI tools to obtain feedback on the manuscript and personally verified the mathematical arguments.
\vspace{2mm}
 
 \noindent
 \textbf{Acknowledgements:}
 The second-named author is grateful to Alapan Mukhopadhyay for prior collaboration, and to Benjamin Antieau, Bhargav Bhatt, and Matthew Morrow for many past discussions on this problem.
 
\section{Generalities on Milnor algebras and the cotangent complex}\label{sec:milnor}
In this note, we will be using rings that are similar to $R_0$. Let us record the following general definition.
 
\begin{definition}[Milnor algebra]\label{maindef}
    Let $f \in k[x_1, \ldots, x_n].$ Let $P_n:= {k}[x_1,\ldots, x_n]_{\mathfrak m}$, where $\mathfrak m := (x_1, \ldots, x_n)$. Define the Milnor algebra $S(f)$ (cf.~\cite{Milnor68}) to be $$P_n/ (df/dx_1, \ldots, df/dx_n).$$
\end{definition}
 
If $S(f)$ is a finite dimensional $k$-vector space, then it follows that $S(f)$ is an lci, Artinian local ring. In this note, we aim to build a sequence of Milnor algebras whose transition maps induce the zero map on homology of the cotangent complex.

The following property of Milnor algebras will play a crucial role:
\begin{proposition}
  Let $f \in k[x_1,\ldots, x_n]$ be such that $S:=S(f)$ is a finite dimensional $k$-algebra. Then 
 
  $$L_{S/k} \simeq \mathrm{cofib}(S^n \xrightarrow{\mathrm{Hess}} S^n),$$ where $\mathrm{Hess}:= (\partial^2f/\partial x_i \partial x_j ).$
\end{proposition}{}
 
\begin{proof}
    Since $S$ is lci, one may calculate $L_{S/k}$ via a two-term complex \cite[Tag~08SJ]{stacks-project}, \cite{Illusie1971}, which identifies with the Hessian.
\end{proof}

\begin{proposition}\label{imp}
    Let $p: S(f) \to S(g)$ be a local $k$-algebra homomorphism of lci Milnor rings where $f \in k[x_1, \ldots, x_n]$ and $g \in k[x_1, \ldots, x_m].$ Suppose that $p$ induces the zero map on K\"ahler differentials and $p(\mathfrak m_{S(f)})$ annihilates $\Omega_{S(g)/k}$. Then $p$ induces the zero map on homology of the cotangent complex.
\end{proposition}{}
 
\begin{proof}
    Let $S:= S(f)$, $\mathfrak{m}$ be the maximal ideal of $S$, and $T:= S(g)$. It suffices to show that $p$ induces the zero map on $H_1(L_{S/k}) \to H_1(L_{T/k}).$ Since the Hessian matrix is symmetric, we have a $T$-linear identification $H_1 (L_{T/k}) \simeq \mathrm{Hom}_T (\Omega_{T/k}, T)$. Therefore, as an $S$-module, $H_1 (L_{T/k})$ is killed by $\mathfrak m$, since $\mathfrak m$ kills $\Omega_{T/k}$ by hypothesis. 
    
    Since $p$ induces the zero map on K\"ahler differentials, the map $L_{S/k} \to \Omega^1_{T/k}$ is the zero map and the map $L_{S/k} \to L_{T/k}$ factors through $L_{S/k} \to H_1 ( L_{T/k})[1] \to L_{T/k}.$
    
    To prove our claim, it suffices to show that $H_1 (L_{S/k}) \to H_1 (L_{S/k}\otimes_S k)$ is the zero map. For this, under the identification $H_1 (L_{S/k}) \simeq \mathrm{Hom}(\Omega^1_{S/k}, S)$, it suffices to show that for any $D \in \mathrm{Der}_k(S)$, $D(x_i) \in \mathfrak{m}$. Indeed, it suffices to show that $D(x_i)$ is not a unit. Since $x_i^N=0$ for some large $N$, we have $0= Nx_i^{N-1}D(x_i)$. Since $k$ has characteristic zero, by descending induction, this shows that $D(x_i)$ cannot be a unit.
\end{proof}

\begin{remark}
Under the above conditions, in general, we do not expect the map $p$ to induce the zero map on cotangent complexes.   
\end{remark}{}
 
Now we introduce the class of rings that play a crucial role in this paper.
\begin{definition}[Gabber--Milnor algebras]\label{def1}
Let $n\ge 2$. Let $\alpha, \beta \in \mathbb{N}^n $. We write $\alpha= (\alpha_1, \ldots, \alpha_n)$ and $\beta= (\beta_1, \ldots, \beta_n).$ 
Suppose that $\alpha_i \ge 2$ and $\beta_i > n \alpha_i$ for all $i$.
Let $P_n:= {k}[x_1,\ldots, x_n]_{\mathfrak m}$, where $\mathfrak m := (x_1, \ldots, x_n)$. Let $f= \prod_i x_i ^{\alpha_i}  + \sum_i x_i^{\beta_i}$. Define $S(\alpha, \beta):= S(f).$

\end{definition}
 
\begin{remark}\label{remark1}
  Let $\Phi \in S(\alpha, \beta)$ be defined as $\Phi:= \prod_i {x_i} ^{\alpha_i}$.    Note that 
  $$\Phi = (-\beta_i/ \alpha_i)x_i^{\beta_i}$$ for every $i$. Therefore,  in $S(\alpha, \beta)$, we have $\Phi^n = c \prod_i x_i^{\beta_i -n\alpha_i } \Phi^n$ for some $c \in k^*.$ By our assumptions, since $\beta_i > n \alpha_i$, $(1- c \prod_{i}x_i ^{\beta_i- n \alpha_i})$ is a unit. Therefore, $\Phi^n = 0.$ This nilpotent element will play a crucial role in this paper.
\end{remark}

\begin{remark}\label{remin}
We show that for an algebraically closed field $k$ the system of equations $\partial f/\partial x_i = 0$ has finitely many solutions in ${k}^n$. Let $(p_1, \ldots, p_n) \in k^n$ be in the zero set. By \Cref{remark1}, one sees that if any of the $p_j=0$, then $p_i=0$ for every $i$. Therefore, all solutions other than $0 \in k^n$ must lie on the torus $(k^*)^n$. The solutions are given by the inverse image of $(-\beta_1/\alpha_1, \ldots, -\beta_n/\alpha_n )$ under the map $(k^*)^n \to (k^*)^n$ that sends
  $$(x_1, \ldots, x_n) \mapsto (\prod_j x_j^{\alpha_j} \cdot x_i^{-\beta_i})_i.$$
  Since this is a homomorphism of the torus as an algebraic group, it is determined by the map $\mathbb{Z}^n \to \mathbb{Z}^n$ (see, e.g., \cite[\S8]{Borel91}) induced by the matrix $B$ whose rows are $\alpha - \beta_i \mathbf{e}_i$ for $1 \le i \le n$. One calculates that $\det(B)= (-1)^n \prod \beta_i (1- \sum \alpha_i/\beta_i)$. Since $0<\alpha_i/\beta_i <1/n$, it follows that $\det (B) \ne 0.$ Therefore, the map on characters is injective, which implies that the map of tori is surjective. Now the cardinality of the inverse image is given by the size of the kernel of the map on tori, which is the same as the size of the cokernel of the induced map on characters, i.e., $|\det(B)|$. The total number of distinct solutions in $k^n$ is therefore $1+ \prod \beta_i (1- \sum \alpha_i/\beta_i)$.
\end{remark}{}

\begin{proposition}
    $S(\alpha, \beta)$ is a finite dimensional $k$-algebra.
\end{proposition}
 
\begin{proof}
  Let $M \gg 0$.  Let $e= (e_1, \ldots, e_n) \in \mathbb{N}^n$ such that $\sum e_i \ge M$. We wish to show that $\prod_i x_i^{ e_i} =0$, which would show that $(x_1, \ldots, x_n)^M = 0$ in $S(\alpha, \beta)$. Let $e_i = q_i \beta_i + r_i$ for $0 \le r_i < \beta_i$. By \Cref{remark1}, in $S(\alpha, \beta)$, $\prod_i x_i ^{e_i}$ is a multiple of $\prod_i x_i^{r_i} \Phi^{\sum q_i}$. Now $\sum {q}_i = \sum (e_i - r_i)/\beta_i \ge (1/ \max_i\beta_i)\sum e_i - n.$ Since $\Phi^n = 0$ and $M \gg 0$, it follows that $(x_1, \ldots, x_n)^M =0$. This gives the desired assertion.
\end{proof}
 
\begin{corollary}\label{usec}
    It follows that $S(\alpha, \beta)$ is an lci, Artinian local $k$-algebra, with residue field $k$.
\end{corollary}
\begin{remark}Let $S:= S(f)$ be the Milnor algebra of a polynomial $f$.
 For simplicity, if we were working over $\mathbb{C}$, one has a residue map $\mathrm{Res}_0: S \to \mathbb{C}$ \cite[Ch.~5, \S1]{GH78}. If $S$ is finite dimensional over $\mathbb{C}$, one has $\mathrm{Res}_0 (H)= \dim S$, where $H$ is the Hessian of $f$ \cite[Ch.~5]{GH78}, \cite{EL77}.
\end{remark}

\begin{proposition}
    In the above setup, $\prod_ix_i^{n\alpha_i -2 }$ is nonzero in $S$.
\end{proposition}
 
\begin{proof}While this can be proven algebraically, we give a sketch of a different, analytic argument using residues.
    In order to prove this statement, by base change, it suffices to treat the case when the base field is $\mathbb{C}$. Let $h:= \prod_ix_i^{n\alpha_i -2 }$ and $f= \prod_i x_i ^{\alpha_i}  + \sum_i x_i^{\beta_i}$. Let $$\omega:= \frac{h \cdot dx_1 \wedge \cdots \wedge  dx_n }{\partial_1f \cdots \partial_nf}.$$ Since the construction of residues at $0$ factors as a linear map $S \to \mathbb{C}$ \cite[Ch.~5, \S1]{GH78}, it suffices to show that $\mathrm{Res}_0 (\omega) \ne 0.$ Using the fact that $\beta_i > n \alpha_i$, one sees that $\omega$ has no residue at $\infty$. Moreover, every critical point $p$ of $f$ in $\mathbb{C}^n$ that is not $0 \in \mathbb{C}^n$ lies on the torus $(\mathbb{C}^*)^n.$ Let $p \ne 0$ be a critical point. The Hessian $H(p)$ at $p$ is calculated to be 
    $\frac{\Phi(p)^n \det M}{(p_1 \cdots p_n)^2},$ where $M:=\alpha \alpha^T - \mathrm{diag}(\alpha_i \beta_i).$ In particular, $\det M \ne 0$ and every critical point is non-degenerate. At such a non-degenerate critical point \cite[Ch.~5, \S1]{GH78}, we have
    $$\mathrm{Res}_p (\omega)= h(p)/H(p) = 1/ \det(M) \ne 0.$$ Suppose that there are $m$ critical points on the torus $(\mathbb{C}^*)^n$. Note that $m>0$ since $\mathbb{C}$ is algebraically closed (cf.~\Cref{remin}). Since the sum of all residues must vanish, we have $\mathrm{Res}_0 (\omega) = - m / \det(M) \ne 0.$ This finishes the proof.
\end{proof}{}
 
\begin{lemma}\label{lemma2}
  In the above setup, $ \Phi^{n-1} \ne 0$. 
\end{lemma}
 
\begin{proof}
Follows from the proposition above since a multiple of $\Phi^{n-1}$ is nonzero.
\end{proof}{}
\begin{remark}\label{rem2}Let $S= S(\alpha, \beta)$. By construction, $df = 0$ in $\Omega_{S/k}$. By \Cref{remark1}, $f = c \Phi$ for some $c \in k^*$. Therefore, it follows that $d\Phi=0$ in $\Omega_{S/k}$.
\end{remark}
 
\begin{proposition}\label{pu1}
Let $S= S(\alpha, \beta).$ Then $\Phi \cdot \Omega_{S/k}=0$.
\end{proposition}
 
\begin{proof}
 Since $df/dx_i=0$ in $S$, one obtains that $\Phi dx_i = c x_i d({x_i} ^{\beta_i})$ for $c \in k^*$.  By \Cref{remark1}, $x_i^{\beta_i} = c' \Phi$ for some $c' \in k^*$. Therefore, we are done by \Cref{rem2}.  
\end{proof}
 
\section{A combinatorial translation}\label{sec:translation}
In this section, assume $k$ to be algebraically closed. Let $n, N \ge 2$ be two integers. Let $P_n := k[x_1, \ldots, x_n]_{\mathfrak m}$ and $P_N:= k[y_1, \ldots, y_N]_{\mathfrak m}$. Let $S:=S(\alpha, \beta)$, and $S':=S(\alpha', \beta')$ be two Gabber--Milnor algebras. Let $\Phi:= \prod_i x_i^{\alpha_i} \in S$ and $\Phi' :=\prod_j y_j^{\alpha'_j} \in S'.$
 
Our goal is to understand constructions of certain ``monomial maps'' $S \to S'$ in terms of combinatorial data associated with $\alpha, \beta, \alpha', \beta'$. Let $\mathbf{e}_i$ denote the standard basis vectors.
 
\begin{definition}[Transfer data of degree $\sigma$] Let $\alpha, \beta \in \mathbb{N}^n$ and $\alpha', \beta' \in \mathbb{N}^N$ be as in \Cref{def1}. Let $\sigma \ge 1$ be an integer. A transfer data from $(\alpha, \beta)$ to $(\alpha', \beta')$ of degree $\sigma$ is given by a matrix
$V \in \mathbb{N}^{N \times n}$ such that the following conditions hold.
 
\begin{enumerate}
    \item $V\alpha = \sigma \alpha'.$
    \item $V(\beta_i \mathbf{e}_i - \alpha) = \sum_j t_{ij}(\beta'_j \mathbf{e}_j - \alpha')$ for all $i$, where $t_{ij} \in \mathbb{N}.$
 
    \item $(\beta_i-1)\,v_i\ge \sum_j t_{ij}\,\beta'_j\mathbf{e}_j$ for every $i$.
\end{enumerate}

\end{definition}
 
\begin{remark}
 From the above conditions, it follows automatically that each column of $V$ must be nonzero.   
\end{remark}{}
The conditions that appear above are precisely designed to construct a monomial map $p: S \to S'$ as we describe below. 
 
First, we note that since $k$ is algebraically closed, one may choose $\lambda_i \in k^*$ such that $\lambda_i^{\beta_i} \cdot \prod \lambda_s^{-\alpha_s} = -\alpha_i/(\beta_i c_i)$ for all $i$, where $c_i:= \prod_j (-\alpha_j'/\beta_j')^{t_{ij}}$. This choice is possible by \Cref{lemma1} below since the vectors $\beta_i \mathbf{e}_i - \alpha$ are linearly independent.
 
\begin{lemma}\label{lemma1} Let $k$ be algebraically closed.
  Let $B$ be an integer matrix such that $\det(B) \ne 0$. Then the map $(k^*)^n \to(k^*)^n  $ defined by sending $(\lambda_1, \ldots, \lambda_n ) \mapsto (\prod_j \lambda_j^{B_{ij}})_i$ is surjective.
\end{lemma}
 
\begin{proof}
   This follows from the fact that the induced map at the level of characters of the torus is injective.  
\end{proof}

Now, let $\gamma: P_n \to P_N$ be the map defined by 
 
$$x_i \mapsto \lambda_i \prod_j y_j^{v_{ij}}.$$ 
 
\begin{proposition}
 The map $\gamma$ associated with a transfer data $(V, \sigma)$ above defines a map $p: S \to S'$ such that $p(\Phi)= \prod_i\lambda_i^{\alpha_i}(\Phi')^\sigma$.   
\end{proposition}{}
 
\begin{proof}
    This follows from a straightforward calculation.
\end{proof}
 
\begin{proposition}
   Let $p: S \to S'$ be the map associated to a transfer data $(V, \sigma).$  Then $p(\Phi^{n-1}) \ne 0$ if and only if $\sigma (n-1) < N$.
\end{proposition}
 
\begin{proof}
    Follows from \Cref{lemma2}.
\end{proof}

\begin{proposition}
    Let $p: S \to S'$ be the map associated to a transfer data $(V, \sigma)$. Suppose that $v_{ij} \ge \alpha'_j$ for all $1 \le i \le n$ and $1 \le j \le N$. Suppose that $\mathfrak{m}_S$ is the maximal ideal of $S$. Then $p(\mathfrak{m}_S) \subseteq (\Phi')$.
\end{proposition}
 
\begin{proof}
 This follows directly from the construction of $p$.   
\end{proof}
 
\begin{proposition}
  Suppose that $p: S \to S'$ is a map such that $p(\mathfrak{m}_S) \subseteq (\Phi').$ Then $p$ induces the zero map on homology of the cotangent complex. 
\end{proposition}
 
\begin{proof}
    First we show that $p$ induces the zero map on K\"ahler differentials. It suffices to show that $d (p(x_i))=0.$ To this end, since by our hypothesis, $p(x_i) = w \cdot \Phi'$, we have $d(p(x_i))=  \Phi' dw + w d \Phi'.$ The claim follows from \Cref{rem2} and \Cref{pu1}. The fact that $p$ induces the zero map on all homology groups of the cotangent complex follows from \Cref{imp}.
\end{proof}
 
We summarize the discussion in terms of the following corollary.
 
\begin{corollary}\label{c}
    Let $(V, \sigma)$ be a transfer data from $(\alpha, \beta)$ to $(\alpha', \beta')$. Suppose that $\sigma(n-1) <N$ and $v_{ij} \ge \alpha'_j$ for all $1 \le i \le n, 1 \le j \le N$. Let $p : S \to S'$ be the induced map between Gabber--Milnor algebras. Then 
    \begin{enumerate}
        \item $p$ induces the zero map on homology of cotangent complexes.
        \item $p (\Phi^{n-1}) = c (\Phi'^{\sigma(n-1)})$ for $c \in k^*.$ In particular, $p(\Phi^{n-1}) \ne 0$ in $S'.$
    \end{enumerate}{}
\end{corollary}
 
\begin{definition}
    If a transfer data $(V, \sigma)$ satisfies the two inequalities in the hypothesis of \Cref{c} (i.e., $\sigma(n-1) <N$ and $v_{ij} \ge \alpha'_j$), we will call $(V, \sigma)$ ``good'' transfer data.
\end{definition}

\section{Construction of transfer data}\label{sec:transfer}
Let us fix $(\alpha, \beta)$ and a Gabber--Milnor algebra $S(\alpha, \beta)$. We are interested in figuring out whether there exists a map $p: S(\alpha, \beta) \to S(\alpha', \beta')$ such that $p$ has the two properties in the conclusion of \Cref{c}. One can now approach this question by translating it into the following combinatorial question. Let $\alpha, \beta \in \mathbb{N}^n$ be such that $\alpha_i \ge 2$ and $\beta_i > n\alpha_i$ (as in \Cref{def1}). Does there exist $(\alpha', \beta') \in \mathbb{N}^N$ satisfying analogous conditions (as in \Cref{def1}) and a \emph{good} transfer data $(V, \sigma)$ from $(\alpha, \beta)$ to $(\alpha', \beta')$?
 
We will show that this is always possible under one additional assumption.
 
\begin{definition}\label{d}
    Let $\alpha, \beta \in \mathbb{N}^n$ satisfy the inequalities in \Cref{def1}. We call $(\alpha, \beta)$ \emph{admissible} if 
$$\sum \beta_i +1 \le \sum \alpha_i + \min_i \alpha_i (\beta_i-1).$$
 The corresponding algebra $S(\alpha,\beta)$ will be called an admissible Gabber--Milnor algebra.   
\end{definition}
 
\begin{construction}\label{consss}
Let $(\alpha, \beta)$ be an admissible pair as in \Cref{d}. Let $\sigma \in \mathbb{N}$ be such that $\sum \beta_i +1 \le \sigma \le  \sum \alpha_i + \min_i \alpha_i (\beta_i-1)$. Let $r_i := \sigma - \beta_i$. Let $N:= \sum r_i$. Let $q:= \sigma - \sum \alpha_i$. Consider the partition of $\{1, \ldots, N \}$ as $\bigcup A_i$ where $|A_i| = r_i.$
 
Let $s \ge 1$ be arbitrary. For $1 \le a \le N$, define $\alpha'(s)_a:= s \alpha_i$ and $\beta'(s)_a:= sq \beta_i$, where $i$ is unique with the property that $a \in A_i.$ This defines $\alpha'(s), \beta' (s) \in \mathbb{N}^N.$
 
Let $\mathbf{1}_{A_i} \in \mathbb{N}^N$ denote the indicator vector of $A_i$, i.e., $(v_1, \ldots, v_N)$ where $v_a =1$ if $a \in A_i$ and $v_a=0$ otherwise. Let $V(s) \in \mathbb{N}^{ N \times n} $ be the matrix whose columns are $$v_i(s) := \alpha'(s) + sq \mathbf{1}_{A_i}.$$
\end{construction}
 
\begin{proposition}\label{maincom}
    Let $(\alpha, \beta)$ be an admissible pair. 
    
    \begin{enumerate}
        \item  For each $s \ge 1$, the pair $(\alpha'(s), \beta'(s))$ satisfies the two inequalities in the definition of Gabber--Milnor algebras (\Cref{def1}).
 
        \item $(V(s), \sigma)$ is a \emph{good} transfer data.
 
        \item For $s \gg 0$, $(\alpha'(s), \beta'(s))$ is an admissible pair.
    \end{enumerate}

\end{proposition}
 
\begin{proof}
   One checks $(1)$ directly. For (2), let $t_{ia} \in \mathbb{N}$ be defined so that $t_{ia}=1$ if $a \in A_i$ and zero otherwise. Then one checks that $(V(s), \sigma)$ gives a transfer data. The fact that it is ``good'' can be checked directly. For (3), the admissibility condition for $(\alpha'(s), \beta'(s))$ amounts to $$sq \sum r_i \beta_i + 1 \le s \sum r_i \alpha_i + \min_i s \alpha_i (sq \beta_i -1).$$ Since the right hand side grows quadratically, the inequality holds for $s \gg 0.$
\end{proof}
 
\begin{proposition}\label{sad} Let $\alpha, \beta \in \mathbb{N}^n.$
    Let $S(\alpha, \beta)$ be an admissible Gabber--Milnor algebra. Then there exists another admissible Gabber--Milnor algebra $S(\alpha', \beta')$ and a map $p: S(\alpha, \beta) \to S(\alpha', \beta')$ such that
    \begin{enumerate}
        \item     $p$ induces the zero map on homology of cotangent complexes.
 
        \item $p(\Phi)= c \Phi'^\sigma$ for some $c \in k^*$ and $\sigma \in \mathbb{N}$ and $p(\Phi^{n-1}) \ne 0.$
    \end{enumerate}{}
 
\end{proposition}
 
\begin{proof}
    Follows from \Cref{maincom} and \Cref{c}.
\end{proof}
 
\begin{proof}[Proof of main theorem]
 Since $L_{\overline{k}/k}=0$ \cite[Tag~08R2]{stacks-project}, one may without loss of generality suppose that $k$ is algebraically closed. Start with an admissible Gabber--Milnor algebra $A_1:= S(\alpha, \beta)$, and construct a sequence of Gabber--Milnor algebras $(A_1 \to A_2 \to \ldots)$  using \Cref{sad}. Let $A:= \varinjlim_n A_n$. By \Cref{usec}, each $A_n$ is an Artinian local ring. Hence every element of $A$ is either a unit or nilpotent, so $A$ is local. It follows that $L_{A/k}=0$ \cite[Tag~08S9]{stacks-project}. Further, the nilpotent element $\Phi^{n-1} \in A_1$ remains nonzero in the colimit $A$.  
\end{proof}
 
\begin{remark}
Note that $\alpha = (2,2)$ and $\beta= (m,m)$ with $m \ge 5$ (corresponding to $S(f)$ for $f=x^2y^2 + x^m + y^m$) is an admissible pair. Therefore, in the above proof, one may take $A_1 = S(f).$  
\end{remark}

%% file: part2.tex
\section{Nilpotence and descendability}\label{sec:desc}

\begin{notation}
  \label{nota:Cech-cplx}Let $f \of R \rightarrow S$ be a map of
  $\mathbb{E}_{\infty}$-rings, and let $S^{\otimes_R^{\mathbb{L}} (\bullet +
  1)}$ denote its Čech (aka. Amitsur) complex.
\end{notation}

In the context of \Cref{nota:Cech-cplx}, there are levels of descendabilities,
and we focus on the first two levels:
\begin{description}
  \item[Adams-completeness] for every $R$-module $M$, the canonical map
  \[ M \longrightarrow \lim_{[n] \in \tmmathbf{\Delta}} M
     \otimes_R^{\mathbb{L}} S^{\otimes_R^{\mathbb{L}} (n + 1)} \]
  is an equivalence.
  
  \item[Descent of objects] The canonical functor
  \[ D (R) \longrightarrow \lim_{[n] \in \tmmathbf{\Delta}} D
     (S^{\otimes_R^{\mathbb{L}} (n + 1)}) \]
  of presentably symmetric monoidal $\infty$-categories is an equivalence.
\end{description}
Note that descent of objects implies Adams-completeness\footnote{Actually,
Adams-completeness is precisely the full faithfulness of descent of objects,
as the Adams completion
\[ M \longrightarrow \lim_{[n] \in \tmmathbf{\Delta}} M \otimes_R^{\mathbb{L}}
   S^{\otimes_R^{\mathbb{L}} (n + 1)} \]
is the unit of the adjunction
\[ D (R) \rightleftarrows \lim_{[n] \in \tmmathbf{\Delta}} D
   (S^{\otimes_R^{\mathbb{L}} (n + 1)}) . \]}. Recall that a map $f \of R
\rightarrow S$ of $\mathbb{E}_{\infty}$-rings is {\tmdfn{descendable}} if
there exists $n \in \mathbb{N}$ such that the canonical map
$I^{\otimes_R^{\mathbb{L}} n} \rightarrow R$ is null-homotopic, where $I
\assign \tmop{fib} (f \of R \rightarrow S)$. This is true for maps $f \of R
\rightarrow S$ of truncated connective $\mathbb{E}_{\infty}$-rings such that
the induced map $\pi_0  (f) \of \pi_0 (R) \rightarrow \pi_0 (S)$ is surjective
with nilpotent kernel by virtue of {\cite[Ex~3.1~\&~3.2]{Mathew2018a}}, and in
particular, for surjective maps of ordinary commutative rings with nilpotent
kernel. In this section,
\begin{enumerate}
  \item we show that if we replace nilpotence by local nilpotence, then the
  first statement is incorrect, and an example is furnished by the previous
  counterexample (\Cref{ex:aug-k-alg-van-cot-cplx-non-Adams-cpl}), which also
  leads to non-locally-nil-invariance of Hodge-completed derived de Rham
  cohomology and periodic cyclic homology in char $0$
  (\Cref{rem:HP-non-loc-nilp-inv}); and
  
  \item we give some slight weakenings of nilpotence, for which (variants of)
  descent of objects along with Adams-completeness remains true
  (\Cref{thm:weak-phantom-desc-comonad,ex:weak-phantom-desc-E-infty-rings,thm:pi-0-weakly-phantom-desc}).
\end{enumerate}
The first goal is accomplished by the following lemma.

\begin{lemma}
  \label{lem:formal-sm-adams-mult-eq}Let $R \rightarrow S$ be a map of
  animated rings such that the induced map $\pi_0 (R) \rightarrow \pi_0 (S)$
  is surjective. Suppose that the cotangent complex $L_{S / R}$ is
  contractible. Then the map
  \[ \lim_{[n] \in \tmmathbf{\Delta}} S^{\otimes_R^{\mathbb{L}} (n + 1)}
     \longrightarrow S \]
  of (nonconnective) derived commutative rings induced by multiplication maps
  $S^{\otimes_R^{\mathbb{L}} (\bullet + 1)} \rightarrow S$ is an equivalence.
\end{lemma}

\begin{proof}
  This is an immediate consequence of {\cite[Prop~4.1.6]{Bhatt2026}}.
\end{proof}

\begin{example}
  \label{ex:aug-k-alg-van-cot-cplx-non-Adams-cpl}Let $k$ be an animated ring,
  and $A$ an augmented animated $k$-algebra. Then the composite map
  \[ A \longrightarrow \lim_{[n] \in \tmmathbf{\Delta}}
     k^{\otimes_A^{\mathbb{L}} (n + 1)} \longrightarrow k \]
  coincides with the augmentation map $A \rightarrow k$. Suppose that the
  cotangent complex $L_{A / k}$ is contractible. Then by transitivity sequence
  \[ L_{A / k} \otimes_A^{\mathbb{L}} k \longrightarrow L_{k / k}
     \longrightarrow L_{k / A} \]
  for maps $k \rightarrow A \rightarrow k$ of animated rings, the cotangent
  complex $L_{k / A}$ is contractible as well. Then by
  \Cref{lem:formal-sm-adams-mult-eq}, the Adams completion $A \rightarrow
  \lim_{[n] \in \tmmathbf{\Delta}} k^{\otimes_A^{\mathbb{L}} (n + 1)}$ is
  equivalent to the augmentation map $A \rightarrow k$ (which is surjective on
  $\pi_0$). In particular, if the animated $k$-algebra $A$ is not $k$, then
  the augmentation map $A \rightarrow k$ is not Adams complete. For example,
  let $k$ be an algebraically closed field of characteristic zero and let $A$
  be any $k$-algebra as in \Cref{prop1}. By \Cref{rem:local-residue}, the
  canonical augmentation $A \rightarrow k$ has locally nilpotent kernel.
  In this example, both $A$ and $k$ are concentrated in degree $0$.
\end{example}

This example gives rise to non-invariance of Hodge-completed derived de Rham
cohomology and periodic cyclic homology for locally nilpotent thickenings in
char $0$.

\begin{remark}
  \label{rem:HP-non-loc-nilp-inv}Let $k$ be an animated $\mathbb{Q}$-algebra,
  and $A$ an augmented animated $k$-algebra with vanishing cotangent complex
  $L_{A / k} = 0$ as in \Cref{ex:aug-k-alg-van-cot-cplx-non-Adams-cpl}.
  \begin{itemize}
    \item Then {\cite[Prop~4.16]{Bhatt2012}} functorially identifies
    Hodge-completed derived de Rham cohomology $\widehat{\tmop{dR}}_{k / A}$
    with the Adams completion $\lim_{[n] \in \tmmathbf{\Delta}}
    k^{\otimes_A^{\mathbb{L}} (n + 1)}$, which is $k$ by
    \Cref{ex:aug-k-alg-van-cot-cplx-non-Adams-cpl}, thus the canonical map
    $\widehat{\tmop{dR}}_{A / A} \rightarrow \widehat{\tmop{dR}}_{k / A}$ is
    equivalent to the map $A \rightarrow k$. By {\cite[Thm~1.2]{Bals2024}}, we
    have an identification
    \[ \tmop{HP} (k / A) \simeq \prod_{n \in \mathbb{Z}} k [2 n] \]
    functorial in such augmented animated $k$-algebras $A$. Consequently, the
    canonical map $\tmop{HP} (A / A) \rightarrow \tmop{HP} (k / A)$ is an
    equivalence if and only if the canonical map $A = \widehat{\tmop{dR}}_{A /
    A} \rightarrow \widehat{\tmop{dR}}_{k / A} = k$ is an equivalence.
    Taking $k$ and $A$ as at the end of \Cref{ex:aug-k-alg-van-cot-cplx-non-Adams-cpl},
    we see that the map $\tmop{HP} (A / A) \rightarrow \tmop{HP} (k / A)$
    need not be an equivalence even when both $A$ and $k$ are concentrated
    in degree $0$ and the augmentation ideal is locally nilpotent.
    
    \item On the other hand, as $L_{A / k} = 0$, we see that $\tmop{gr}_H^d
    \tmop{dR}_{A / k} = 0$ for $d \in \mathbb{N}_{> 0}$, and thus the map
    $\widehat{\tmop{dR}}_{A / k} \rightarrow \tmop{gr}_H^0 \tmop{dR}_{A / k} =
    A$ is an equivalence. By {\cite[Thm~1.2]{Bals2024}}, we have an
    identification
    \[ \tmop{HP} (A / k) \simeq \prod_{n \in \mathbb{Z}} A [2 n] \]
    functorial in such augmented animated $k$-algebras $A$. Consequently, the
    canonical map $\tmop{HP} (A / k) \rightarrow \tmop{HP} (k / k)$ is an
    equivalence if and only if the augmentation map $A \rightarrow k$ is an
    equivalence. Taking $k$ and $A$ as at the end of
    \Cref{ex:aug-k-alg-van-cot-cplx-non-Adams-cpl}, we see that the map
    $\tmop{HP} (A / k) \rightarrow \tmop{HP} (k / k)$ need not be an equivalence
    even when both $A$ and $k$ are concentrated in degree $0$ and the
    augmentation ideal is locally nilpotent.
  \end{itemize}
\end{remark}

The rest of this section is devoted to the second goal. We first record a
result due to Robert {\tmname{Burklund}}, which states that descent of objects
holds for {\tmdfn{phantom descendable maps}}. We present it in a general
framework d'après {\cite{Clausen2025,Levy2025}}, after discussions with
ChatGPT-6.x-Astra. Before that, we briefly recall the strategy presented in
{\cite[Thm~2.41]{Mathew2018a}}.

\begin{remark}
  \label{rem:strategy-desc-objs}Let $R \rightarrow S$ be a descendable map of
  $\mathbb{E}_{\infty}$-rings. By {\cite[Lem~D.3.5.7]{Lurie2018}}, descent of
  objects is equivalent to the comonadicity of the base change functor $(-)
  \otimes_R^{\mathbb{L}} S \of D (R) \rightarrow D (S)$, and by
  Barr--Beck(--Lurie) monadicity theorem, it suffices to show that
  \begin{enumerate}
    \item the functor $(-) \otimes_R^{\mathbb{L}} S \of D (R) \rightarrow D
    (S)$ is conservative; and
    
    \item the functor $(-) \otimes_R^{\mathbb{L}} S \of D (R) \rightarrow D
    (S)$ preserves totalizations in $D (R)$ which admits a splitting after
    this base change.
  \end{enumerate}
  The key to establish the second property in {\cite[Thm~2.41]{Mathew2018a}}
  is to show that the base change functor reflects {\tmem{quickly converging
  towers}}. Actually, the first property can also be deduced from some
  reflection property (\Cref{prop:weak-phantom-desc-conserv}).
\end{remark}

Our strategy is to establish a version of this reflection property in the
general framework of {\tmdfn{weakly phantom descendable functors}} between
dualizable stable $\infty$-categories. Recall that a map $x \rightarrow y$ in
a presentable stable $\infty$-category $\mathcal{C}$ is {\tmdfn{phantom}}
{\cite[Def~6.5]{Clausen2025}} if, for every colimit-preserving functor $F \of
\mathcal{C} \rightarrow \tmop{Sp}$, the induced map
\[ \pi_0 (F x) \longrightarrow \pi_0 (F y) \]
of abelian groups is zero. We have an alternative characterization of phantom
maps in dualizable categories, which is a dualizable counterpart of
{\cite[Cor~B.2.4]{Neeman2001}}.

\begin{lemma}
  \label{lem:phantom-map-add-test}Let $\mathcal{C}$ be a presentable stable
  $\infty$-category, and $f \of x \rightarrow y$ a map in $\mathcal{C}$.
  Consider the following statements.
  \begin{enumerate}
    \item The map $f$ is phantom.
    
    \item For every filtered-colimit-preserving additive functor $H \of
    \mathcal{C} \rightarrow \tmop{Ab}$, the map $H (f)$ is zero.
    
    \item For every filtered-colimit-preserving additive functor $F \of
    \mathcal{C} \rightarrow \mathcal{D}$, where $\mathcal{D}$ is an additive
    $1$-category with filtered colimits, the map $F (f)$ is zero.
  \end{enumerate}
  Then the third implies the second, and the second implies the first. Suppose
  in addition that the presentable stable $\infty$-category $\mathcal{C}$ is
  dualizable, then all these statements are equivalent.
\end{lemma}

\begin{proof}
  By definition, the third implies the second, and the second implies the
  first. It remains to show that the first implies the third if $\mathcal{C}$
  is dualizable. We suppose that $f$ is a phantom map.
  
  Let $S \subseteq \mathcal{C}_{/ x}$ be the collection of maps $g \of z
  \rightarrow x$ such that the map $F (f \circ g) \of F z \rightarrow F y$ is
  zero. We first show that, the collection $S$ is stable under filtered
  colimits.
  
  Indeed, let $(g_i \of z_i \rightarrow x)_{i \in I}$ be a filtered diagram in
  $\mathcal{C}_{/ x}$ with $g_i \in S$. Let $z \assign \tmop{colim}_{i \in I}
  z_i$ and $g \of z \rightarrow x$ be the induced map. Then the canonical map
  \[ \tmop{Hom}_{\mathcal{D}} (F z, F y) \longrightarrow \lim_{i \in I}
     \tmop{Hom}_{\mathcal{D}} (F z_i, F y) \]
  is an equivalence of abelian groups. The object $F (f \circ g) \in
  \tmop{Hom}_{\mathcal{D}} (F z, F y)$ is mapped to $0 \in
  \tmop{Hom}_{\mathcal{D}} (F z_i, F y)$. Since $\mathcal{D}$ is a
  $1$-category, this implies that $F (f \circ g)$ is zero itself.
  
  Now let $g \of z \rightarrow x$ be a map with $z$ being compactly
  exhaustible, i.e. an object of the form
  \[ \tmop{colim} (z_1 \rightarrow z_2 \rightarrow \cdots) \]
  where every transition map is compact. Then the induced map $z_j \rightarrow
  z$ is compact, and by {\cite[Ex~6.7]{Clausen2025}}, the composite map $z_j
  \rightarrow z \xrightarrow{g} x \xrightarrow{f} y$ is zero. It follows that
  the composite map $z_j \rightarrow z \xrightarrow{g} x$ lies in $S$. Then
  since $S$ is stable under filtered colimits, we have $g \in S$. The result
  then follows from {\cite[Thm~2.39]{Ramzi2024}}, which says that compactly
  assembled $\infty$-categories are generated by compactly exhaustible objects
  under filtered colimits.
\end{proof}

The following notion of {\tmdfn{weak phantom descendability}} in the special
case of compactly generated stable $\infty$-categories was introduced in
{\cite[Def~7.8]{Levy2025}}.

\begin{definition}
  \label{def:weak-phantom-desc}Let $F \of \mathcal{C} \rightarrow \mathcal{D}$
  be a colimit-preserving functor of presentable stable $\infty$-categories
  which is strongly continuous in the sense that its right adjoint $G$
  preserves small colimits.
  \begin{enumerate}
    \item Let $x \in \mathcal{C}$ be an object. We say that the functor $F$ is
    {\tmdfn{weakly phantom descendable at $x$}} if there exists a natural
    number $n \in \mathbb{N}$ and a tower
    \[ x^n \rightarrow x^{n - 1} \rightarrow \cdots \rightarrow x^0 = x \]
    in $\mathcal{C}$ of length $n$ such that the object $\tmop{cofib} (x^{j +
    1} \rightarrow x^j) \in \mathcal{C}$ lies in the essential image of $G$
    for $j = 0, \ldots, n - 1$, and the composite map $x^n \rightarrow x$ is
    phantom. In this case, we say that the functor $F$ is weakly phantom
    descendable {\tmdfn{of index$\nosymbol \leq n$}} at $x$.
    
    \item We say that the functor $F$ is {\tmdfn{weakly phantom descendable}}
    if there exists a natural number $n \in \mathbb{N}$ such that, for every
    object $x \in \mathcal{C}$, the functor $F$ is weakly phantom descendable
    of index$\nosymbol \leq n$ at $x$. In this case, we say that the functor
    $F$ is weakly phantom descendable {\tmdfn{of index$\nosymbol \leq n$}}.
  \end{enumerate}
\end{definition}

\begin{remark}
  Let $\mathcal{C}$ be a stable $\infty$-category, and $x \in \mathcal{C}$ an
  object. Then by stability, the functor $\tmop{cofib} \of \mathcal{C}_{/ x}
  \rightarrow \mathcal{C}_{x \mathord{/}}$ is an equivalence of categories. In
  particular, we may translate every tower $(x^n \rightarrow x^{n - 1}
  \rightarrow \cdots \rightarrow x^0 = x)$ terminating at $x$ to a tower $(x =
  y^{n + 1} \rightarrow y^n \rightarrow \cdots \rightarrow y^1 = \tmop{cofib}
  (x^1 \rightarrow x^0))$ starting with $x$. This shows that
  \Cref{def:weak-phantom-desc} generalizes {\cite[Def~7.8]{Levy2025}}.
\end{remark}

Now we extract the essential construction in the proof of
{\cite[Prop~4.28]{Levy2025}}, which establishes weak initiality of a specific
``$I$-adic'' tower, which allows us to test weak phantom descendability on the
same ``$I$-adic'' tower (\Cref{prop:adic-weak-phantom-desc}).

\begin{lemma}
  \label{lem:I-adic-tow-initial}Let $\mathcal{C}
  \underset{G}{\overset{F}{\longrightleftarrows}} \mathcal{D}$ be an
  adjunction of exact functors between stable $\infty$-categories, and denote
  by $I$ the endofunctor $\tmop{fib} (\tmop{id}_{\mathcal{C}} \rightarrow G
  F)$. Let $n \in \mathbb{N}$ be a natural number. Then
  \begin{enumerate}
    \item for $j \in \mathbb{N}$, the object $\tmop{cofib} (I^{j + 1} x
    \rightarrow I^j x) \in \mathcal{C}$ lies in the essential image of $G$;
    and
    
    \item for every tower
    \[ x^n \rightarrow x^{n - 1} \rightarrow \cdots \rightarrow x^0 = x \]
    of length $n$ such that the object $\tmop{cofib} (x^{j + 1} \rightarrow
    x^j) \in \mathcal{C}$ lies in the essential image of $G$ for $j = 0,
    \ldots, n - 1$, there exists a map
    \[
      \begin{tikzcd}[column sep=1.85em, row sep=1.65em]
        I^n x \arrow[r] \arrow[d]
        & I^{n - 1} x \arrow[r] \arrow[d]
        & \cdots \arrow[r]
        & I x \arrow[r] \arrow[d]
        & x \arrow[d,equal] \\
        x^n \arrow[r]
        & x^{n - 1} \arrow[r]
        & \cdots \arrow[r]
        & x^1 \arrow[r]
        & x
      \end{tikzcd}
    \]
    of towers in $\mathcal{C}$.
  \end{enumerate}
\end{lemma}

\begin{proof}
  The first statement follows from the fact that $\tmop{cofib} (I^{j + 1} x
  \rightarrow I^j x) = G F I^j x$. For the second statement, we may construct
  a map recursively on $n \in \mathbb{N}$, and it suffices to construct such a
  map for $n = 1$ (and for general $n$, apply this procedure to $I^{n - 1}
  x$). By assumption, we may pick $d^0 \in \mathcal{D}$ such that
  $\tmop{cofib} (x^1 \rightarrow x^0) \simeq G d^0$. This gives rise to a
  commutative diagram
  \[
    \begin{tikzcd}[column sep=2.4em, row sep=1.65em]
      x \arrow[r] \arrow[d,equal]
      & G F x \arrow[d] \\
      x \arrow[r]
      & G d^0
    \end{tikzcd}
  \]
  by adjunction, where the top horizontal map is the unit map on $x$. Taking
  the horizontal fibers, we get a commutative diagram
  \[
    \begin{tikzcd}[column sep=2.4em, row sep=1.65em]
      I x \arrow[r] \arrow[d]
      & x \arrow[d,equal] \\
      x^1 \arrow[r]
      & x^0
    \end{tikzcd}
  \]
  which is what we want.
\end{proof}

As phantom maps form a 2-sided ideal in the homotopy category
{\cite[Lem~6.8]{Clausen2025}}, by \Cref{lem:I-adic-tow-initial}, we get

\begin{proposition}
  \label{prop:adic-weak-phantom-desc}Let $\mathcal{C}
  \underset{G}{\overset{F}{\longrightleftarrows}} \mathcal{D}$ be an
  adjunction of exact functors between presentable stable $\infty$-categories,
  and denote by $I$ the endofunctor $\tmop{fib} (\tmop{id}_{\mathcal{C}}
  \rightarrow G F)$. Let $x \in \mathcal{C}$ be an object, and $n \in
  \mathbb{N}$ a natural number. Then the following statements are equivalent.
  \begin{enumerate}
    \item There exists a tower
    \[ x^n \rightarrow x^{n - 1} \rightarrow \cdots \rightarrow x^0 = x \]
    in $\mathcal{C}$ of length $n$ such that the object $\tmop{cofib} (x^{j +
    1} \rightarrow x^j) \in \mathcal{C}$ lies in the essential image of $G$
    for $j = 0, \ldots, n - 1$, and the composite map $x^n \rightarrow x$ is
    phantom.
    
    \item The canonical map $I^n x \rightarrow x$ is phantom.
  \end{enumerate}
\end{proposition}

\begin{example}
  \label{ex:weak-phantom-desc-conn-rings}Let $R \rightarrow S$ be a map of
  connective $\mathbb{E}_{\infty}$-rings which is surjective on $\pi_0$.
  Suppose that the map $D (R) \rightarrow D (S)$ is weakly phantom descendable
  of index$\nosymbol \leq d$ at a connective $R$-module $M$. Let $I \assign
  \tmop{fib} (R \rightarrow S)$. By assumption, the $R$-module $I$ is
  connective, and the map
  \[ I^{\otimes_R^{\mathbb{L}} d} \otimes_R^{\mathbb{L}} M \longrightarrow M
  \]
  is phantom. Applying the definition of phantomness to the forgetful functor
  $D (R) \rightarrow \tmop{Sp}$, we see that the map $\pi_0
  (I)^{\otimes_{\pi_0 (R)} d} \otimes_{\pi_0 (R)} \pi_0 (M) \rightarrow \pi_0
  (M)$ is zero. In particular, if a surjective map $R \rightarrow S$ of
  commutative rings is weakly phantom descendable, then its kernel is
  nilpotent, and this map is descendable.
\end{example}

It turns out that weakly phantom descendable functors reflect phantomness up
to a composition (\Cref{prop:weak-phantom-desc-refl-phantom}), which will be
used to establish a reflection property of phantom quickly convergent towers
(\Cref{prop:weak-phantom-desc-funs-refl-phantom-quick-conv-tows}), a phantom
analogue of {\cite[Prop~3.27]{Mathew2016}}.

\begin{lemma}
  \label{lem:phantom-adjunct}Let $F \of \mathcal{C} \rightarrow \mathcal{D}$
  be a colimit-preserving functor of presentable stable $\infty$-categories
  which is strongly continuous in the sense that its right adjoint $G$
  preserves small colimits. Let $I$ denote the endofunctor $\tmop{fib}
  (\tmop{id}_{\mathcal{C}} \rightarrow G F)$. Then for every map $f \of x
  \rightarrow y$ in $\mathcal{C}$, the following statements are equivalent.
  \begin{enumerate}
    \item The map $F f \of F x \rightarrow F y$ in $\mathcal{D}$ is phantom.
    
    \item The composite map $x \xrightarrow{f} y \rightarrow G F y$ in
    $\mathcal{C}$ is phantom.
    
    \item For every colimit-preserving functor $H \of \mathcal{C} \rightarrow
    \tmop{Sp}$, we have
    \[ \tmop{Im} \left( \pi_0 (H x) \xrightarrow{\pi_0 (H f)} \pi_0 (H y)
       \right) \subseteq \tmop{Im} (\pi_0 (H I y) \rightarrow \pi_0 (H y)) .
    \]
  \end{enumerate}
\end{lemma}

\begin{proof}
  The equivalence of the first two statements follows from abstract nonsense
  of adjunctions. Indeed, by naturality of the unit transformation
  $\tmop{id}_{\mathcal{C}} \rightarrow G F$, we may rewrite the composite $x
  \xrightarrow{f} y \rightarrow G F y$ as $x \rightarrow G F x \xrightarrow{G
  F f} G F y$. Since the map $F f$ is phantom and the functor $G$ preserves
  small colimits, by {\cite[Lem~6.8]{Clausen2025}}, the map $G F f$ and thus
  the composite $x \rightarrow G F \xrightarrow{G F f} G F y$ is phantom.
  Conversely, suppose that the composite map $x \xrightarrow{f} y \rightarrow
  G F y$ is phantom, then as the functor $F$ preserves small colimits, by
  {\cite[Lem~6.8]{Clausen2025}}, the composite map $F x \xrightarrow{F f} F y
  \rightarrow F G F y$ is phantom, thus so is the composite
  \[ \left( F x \xrightarrow{F f} F y \rightarrow F G F y \rightarrow F y
     \right) = F f \]
  by triangular identities.
  
  The equivalence of the second and the third statement follows from
  definition. Indeed, by exact sequence
  \[ \pi_0 (H I y) \longrightarrow \pi_0 (H y) \longrightarrow \pi_0 (H G F y)
  \]
  of abelian groups, the third statement is equivalent to saying that, for
  every colimit-preserving functors $H \of \mathcal{C} \rightarrow \tmop{Sp}$,
  the composite map
  \[ \pi_0 (H x) \xrightarrow{\pi_0 (H f)} \pi_0 (H y) \rightarrow \pi_0 (H G
     F y) \]
  is zero, which is the second statement.
\end{proof}

\begin{proposition}
  \label{prop:weak-phantom-desc-refl-phantom}Let $F \of \mathcal{C}
  \rightarrow \mathcal{D}$ be a colimit-preserving functor of presentable
  stable $\infty$-categories which is strongly continuous in the sense that
  its right adjoint $G$ preserves small colimits. Let $x \in \mathcal{C}$ be
  an object, and $n \in \mathbb{N}$ a natural number. Then the following
  statements are equivalent.
  \begin{enumerate}
    \item For every tower
    \[ x^n \xrightarrow{f_{n - 1}} x^{n - 1} \xrightarrow{f_{n - 2}} \cdots
       \xrightarrow{f_1} x^1 \xrightarrow{f_0} x^0 = x \]
    in $\mathcal{C}$ of length $n$ such that $F (f_j)$ is phantom for $j = 0,
    \ldots, n - 1$, the composite map $x^n \rightarrow x$ is phantom.
    
    \item For every tower
    \[ x^n \xrightarrow{f_{n - 1}} x^{n - 1} \xrightarrow{f_{n - 2}} \cdots
       \xrightarrow{f_1} x^1 \xrightarrow{f_0} x^0 = x \]
    in $\mathcal{C}$ of length $n$ such that $F (f_j)$ is null-homotopic for
    $j = 0, \ldots, n - 1$, the composite map $x^n \rightarrow x$ is phantom.
    
    \item The functor $F$ is weakly phantom descendable of index$\nosymbol
    \leq n$ at $x \in \mathcal{C}$.
  \end{enumerate}
\end{proposition}

\begin{proof}
  As every null-homotopic map is phantom, the first implies the second. It
  follows from \Cref{prop:adic-weak-phantom-desc} that the second implies the
  third. It remains to show that the third implies the first. Fix a tower
  \[ x^n \xrightarrow{f_{n - 1}} x^{n - 1} \xrightarrow{f_{n - 2}} \cdots
     \xrightarrow{f_1} x^1 \xrightarrow{f_0} x^0 = x \]
  in $\mathcal{C}$ such that $F (f_j)$ is phantom for $j = 0, 1, \ldots, n -
  1$. Let $H \of \mathcal{C} \rightarrow \tmop{Sp}$ be a colimit-preserving
  functor. Applying \Cref{lem:phantom-adjunct} to the functor $H \circ I^k$
  and the map $f_{n - k - 1}$ for $0 \leq k < n$, we have
  \begin{eqnarray*}
    \tmop{Im} \left( \pi_0 (H x^n) \xrightarrow{\pi_0 (H f_{n - 1})} \pi_0 (H
    x^{n - 1}) \right) & \subseteq & \tmop{Im} (\pi_0 (H I x^{n - 1})
    \rightarrow \pi_0 (H x^{n - 1}))\\
    \tmop{Im} (\pi_0 (H I x^{n - 1}) \rightarrow \pi_0 (H I x^{n - 2})) &
    \subseteq & \tmop{Im} (\pi_0 (H I^2 x^{n - 2}) \rightarrow \pi_0 (H I x^{n
    - 2}))\\
    & \vdots & \\
    \tmop{Im} (\pi_0 (H I^{n - 1} x^1) \rightarrow \pi_0 (H I^{n - 1} x)) &
    \subseteq & \tmop{Im} (\pi_0 (H I^n x) \rightarrow \pi_0 (H I^{n - 1} x))
    .
  \end{eqnarray*}
  Consequently, we have
  \[ \tmop{Im} (\pi_0 (H x^n) \rightarrow \pi_0 (H x)) \subseteq \tmop{Im}
     (\pi_0 (H I^n x) \rightarrow \pi_0 (H x)), \]
  and the result follows from \Cref{prop:adic-weak-phantom-desc}.
\end{proof}

Now we deduce an analogue of the conservativity part of
\Cref{rem:strategy-desc-objs} by the reflection property established in
\Cref{prop:weak-phantom-desc-refl-phantom}
(\Cref{prop:weak-phantom-desc-conserv}).

\begin{lemma}[cf.~{\cite[Ex~2.9]{Bunke2024}} \& {\cite[Ex~6.7]{Clausen2025}}]
  \label{lem:id-phantom-zero}Let $\mathcal{C}$ be a dualizable presentable
  stable $\infty$-category, and $x \in \mathcal{C}$ an object. Suppose that
  the map $\tmop{id}_x \of x \rightarrow x$ is phantom. Then $x = 0$.
\end{lemma}

\begin{proof}
  By definition, for every $F \in \tmop{Fun}^L (\mathcal{C}, \tmop{Sp})
  =\mathcal{C}^{\vee}$, we have $\pi_0 (F \tmop{id}_x) = 0$, thus $F x = 0$.
  This implies that the image of $x$ under the composite functor
  \[ \mathcal{C} \longrightarrow \tmop{Fun}^L (\mathcal{C}^{\vee}, \tmop{Sp})
     \longhookrightarrow \tmop{Fun} (\mathcal{C}^{\vee}, \tmop{Sp}) \]
  is zero. The dualizability of $\mathcal{C}$ implies that the first functor
  is an equivalence, and the result follows.
\end{proof}

\begin{proposition}
  \label{prop:weak-phantom-desc-conserv}Let $F \of \mathcal{C} \rightarrow
  \mathcal{D}$ be a colimit-preserving functor of presentable stable
  $\infty$-categories which is strongly continuous in the sense that its right
  adjoint $G$ preserves small colimits. Suppose that
  \begin{enumerate}
    \item the presentable stable $\infty$-category $\mathcal{C}$ is
    dualizable; and
    
    \item the functor $F$ is weakly phantom descendable.
  \end{enumerate}
  Then the functor $F$ is conservative.
\end{proposition}

\begin{proof}
  Let $n \in \mathbb{N}$ be a natural number such that the functor $F$ is
  weakly phantom descendable of index$\nosymbol \leq n$. Let $x \in
  \mathcal{C}$ be an object such that $F (x) = 0$. Then by
  \Cref{prop:weak-phantom-desc-refl-phantom}, the map $\tmop{id}_x =
  \tmop{id}_x^n$ is phantom. It follows from \Cref{lem:id-phantom-zero} that
  $x = 0$.
\end{proof}

Now we come to the second property in \Cref{rem:strategy-desc-objs}. Recall
that, a tower $X^{\ast} \of (\mathbb{N}, \geq) \rightarrow \mathcal{C}$ in a
stable $\infty$-category $\mathcal{C}$
\begin{enumerate}
  \item is {\tmdfn{nilpotent of index$\nosymbol \leq n$}}
  {\cite[Def~2.17]{Mathew2018a}} if for every $j \in \mathbb{N}$, the
  composite transition map $X^{j + n} \rightarrow X^j$ is null-homotopic; and
  it
  
  \item {\tmdfn{converges quickly of index$\nosymbol \leq n$}}
  {\cite[Defs~3.2--3.4]{Mathew2015}} if the limit $\lim_{m \in (\mathbb{N},
  \geq)} X^m$ exists, and the tower
  \[ \tmop{cofib} (\lim_m X^m \rightarrow X^j)_{j \in (\mathbb{N}, \geq)} \]
  is nilpotent of index$\nosymbol \leq n$.
\end{enumerate}
The following example shows how we use splitness of cosimplicial objects when
we invoke Barr--Beck(--Lurie) monadicity in
\Cref{thm:weak-phantom-desc-comonad}.

\begin{example}
  \label{ex:split-tower-quick-conv}Let $\mathcal{C}$ be a stable
  $\infty$-category, and $X^{\bullet} \of \tmmathbf{\Delta} \rightarrow
  \mathcal{C}$ be a cosimplicial object in $\mathcal{C}$. Suppose that
  $X^{\bullet}$ admits a split with augmentation point $X^{- 1}$, which is
  equivalent to $\lim X^{\bullet}$ by
  {\cite[\href{https://kerodon.net/tag/04SH}{Tag 04SH}]{kerodon}}. Then the
  $\tmop{Tot}$-tower of $X$ converges quickly of index$\nosymbol \leq 1$. This
  follows from applying \Cref{lem:split-cosimpl-factor} to the undercategory
  $\mathcal{C}_{X^{- 1} \mathord{/}}$.
\end{example}

\begin{lemma}
  \label{lem:split-cosimpl-factor}Let $\tmmathbf{\Delta}_{\min}$ denote the
  category of non-empty linearly ordered finite sets with morphisms preserving
  minimal elements, and $U \of \tmmathbf{\Delta}_{\min} \rightarrow
  \tmmathbf{\Delta}$ the forgetful functor with left adjoint $C \of
  \tmmathbf{\Delta} \rightarrow \tmmathbf{\Delta}_{\min}$ as in
  {\cite[\href{https://kerodon.net/tag/04S8}{Tag 04S8}]{kerodon}}. Let
  $\mathcal{C}$ be an $\infty$-category with finite limits\footnote{Partial
  totalizations of co-simplicial objects are finite limits up to cofinality by
  {\cite[Lem~1.2.4.17]{Lurie2017}}.}, and $X^{\bullet} \of
  \tmmathbf{\Delta}_{\min} \rightarrow \mathcal{C}$ a split cosimplicial
  object in $\mathcal{C}$. Then the canonical map
  \[ \lim_{\tmmathbf{\Delta}^{\leq n + 1}}  (X \circ \nobracket C
     |_{\tmmathbf{\Delta}^{\leq n + 1}}) \longrightarrow
     \lim_{\tmmathbf{\Delta}^{\leq n}} (X \circ \nobracket C
     |_{\tmmathbf{\Delta}^{\leq n}}) \]
  factors as
  \[ \lim_{\tmmathbf{\Delta}^{\leq n + 1}} (X \circ \nobracket C
     |_{\tmmathbf{\Delta}^{\leq n + 1}}) \longrightarrow X^0 \xrightarrow{h^0}
     X^{- 1} \longrightarrow \lim_{\tmmathbf{\Delta}^{\leq n}} (X \circ
     \nobracket C |_{\tmmathbf{\Delta}^{\leq n}}), \]
  where the map $h^0 \of X^0 \rightarrow X^{- 1}$ is dual to
  {\cite[\href{https://kerodon.net/tag/04SA}{Tag 04SA}]{kerodon}}, and the map
  $X^{- 1} \rightarrow \lim_{\tmmathbf{\Delta}^{\leq n}} (X \circ \nobracket C
  |_{\tmmathbf{\Delta}^{\leq n}})$ is given by the $n$-th truncation of cone
  $C^+$.
\end{lemma}

\begin{proof}
  First, the second composite map can be realized as
  \[ \lim_{\tmmathbf{\Delta}^{\leq n + 1}}  (X \circ \nobracket C
     |_{\tmmathbf{\Delta}^{\leq n + 1}}) \longrightarrow
     \lim_{\tmmathbf{\Delta}_{\min}^{\leq n + 1}}  (X \circ \nobracket C U
     |_{\tmmathbf{\Delta}_{\min}^{\leq n + 1}}) \longrightarrow
     \lim_{\tmmathbf{\Delta}_{\min}^{\leq n + 1}} X \longrightarrow
     \lim_{\tmmathbf{\Delta}^{\leq n}}  (X \circ \nobracket C
     |_{\tmmathbf{\Delta}^{\leq n}}), \]
  as the limit over $\tmmathbf{\Delta}_{\min}^{\leq n + 1}$ is precisely
  evaluating at the initial object $[0] \in \tmmathbf{\Delta}_{\min}^{\leq n +
  1}$ by {\cite[\href{https://kerodon.net/tag/02XW}{Tag 02XW}]{kerodon}},
  where the second map is induced by the counit $\varepsilon \of C U
  \rightarrow \tmop{id}$ of the adjunction $C \dashv U$. We note that the
  functor $C$ restricts to a functor $\tmmathbf{\Delta}^{\leq n} \rightarrow
  \tmmathbf{\Delta}_{\min}^{\leq n + 1}$, and the functor $U$ restricts to a
  functor $\tmmathbf{\Delta}_{\min}^{\leq n + 1} \rightarrow
  \tmmathbf{\Delta}^{\leq n + 1}$. The identification between the first map
  and the second composite map follows from the commutative diagram
  \[
    \begin{tikzcd}[column sep=4.1em, row sep=2.1em]
      T \arrow[r] \arrow[d,equal]
      & \nobracket X \circ C |_{\tmmathbf{\Delta}^{\leq n}} \arrow[r,equal] \arrow[d,"{X \circ (C \eta)}"]
      & \nobracket X \circ C |_{\tmmathbf{\Delta}^{\leq n}} \arrow[d,equal] \\
      T \arrow[r]
      & X \circ \nobracket C U C |_{\tmmathbf{\Delta}^{\leq n}} \arrow[r,"{X \circ (\varepsilon C)}"]
      & \nobracket X \circ C |_{\tmmathbf{\Delta}^{\leq n}}
    \end{tikzcd}
  \]
  in $\tmop{Fun} (\tmmathbf{\Delta}^{\leq n}, \mathcal{C})$, where $T$ is the
  constant functor with value $\lim (\nobracket X \circ C
  |_{\tmmathbf{\Delta}^{\leq n + 1}})$, and $\eta$ is the unit $\tmop{id}
  \rightarrow U C$ of the adjunction $C \dashv U$. The right square is the
  triangular identity of the adjunction $C \dashv U$, and the left square is
  naturality.
\end{proof}

We now introduce a phantom analogue of nilpotence and quick convergence.

\begin{definition}
  Let $\mathcal{C}$ be a presentable stable $\infty$-category, and $X \of
  (\mathbb{N}, \geq) \rightarrow \mathcal{C}$ a tower in $\mathcal{C}$.
  \begin{enumerate}
    \item We say that the tower $X$ is {\tmdfn{phantom nilpotent}} if there
    exists $n \in \mathbb{N}$ such that, for every $j \in \mathbb{N}$, the
    composite transition map $X^{j + n} \rightarrow X^j$ is phantom. In this
    case, we say that the tower $X$ is phantom nilpotent {\tmdfn{of
    index$\nosymbol \leq n$}}.
    
    \item We say that the tower $X$ {\tmdfn{converges phantom quickly (of
    index$\nosymbol \leq n$)}} if the tower
    \[ \tmop{cofib} (\lim_{m \in (\mathbb{N}, \geq)} X^m \rightarrow X^j)_{j
       \in (\mathbb{N}, \geq)} \]
    is phantom nilpotent (of index$\nosymbol \leq n$).
  \end{enumerate}
\end{definition}

\begin{example}
  Let $\mathcal{C}$ be a presentable stable $\infty$-category, and $n \in
  \mathbb{N}$ a natural number. Then every nilpotent tower of index$\nosymbol
  \leq n$ in $\mathcal{C}$ is phantom nilpotent of index$\nosymbol \leq n$,
  and every quickly convergent tower of index$\nosymbol \leq n$ in
  $\mathcal{C}$ converges phantom quickly of index$\nosymbol \leq n$.
\end{example}

We first note that, in dualizable categories, phantom nilpotent towers have
zero limit, which is actually a generalization of \Cref{lem:id-phantom-zero},
with a similar proof.

\begin{lemma}
  Let $\mathcal{C}$ be a dualizable presentable stable $\infty$-category, and
  $X \of (\mathbb{N}, \geq) \rightarrow \mathcal{C}$ a tower in $\mathcal{C}$.
  Suppose that the tower $X$ is phantom nilpotent. Then the sequential limit
  $\lim_n X^n$ is zero.
\end{lemma}

\begin{proof}
  As in the proof of \Cref{lem:id-phantom-zero}, consider the composite
  functor
  \[ \mathcal{C} \longrightarrow \tmop{Fun}^L (\mathcal{C}^{\vee}, \tmop{Sp})
     \longhookrightarrow \tmop{Fun} (\mathcal{C}^{\vee}, \tmop{Sp}) . \]
  By dualizability of $\mathcal{C}$, the first functor is an equivalence, and
  we may compute $\lim_n X^n$ in the second category. By definition of phantom
  nilpotent towers, the limit is zero in the third category, thus it is so in
  the second category.
\end{proof}

Thus we do not have to start with the limit of towers in dualizable
categories.

\begin{corollary}
  \label{cor:aug-phantom-lim}Let $\mathcal{C}$ be a dualizable presentable
  stable $\infty$-category, and $X \of (\mathbb{N} \cup \{ \infty \}, \geq)
  \rightarrow \mathcal{C}$ an augmented tower in $\mathcal{C}$. Suppose that
  the tower $(\tmop{cofib} (X^{\infty} \rightarrow X^n))_{n \in (\mathbb{N},
  \geq)}$ is phantom nilpotent (of index$\nosymbol \leq d$). Then the induced
  map
  \[ X^{\infty} \longrightarrow \lim_{n \in (\mathbb{N}, \geq)} X^n \]
  is an equivalence, and the tower $X$ converges phantom quickly (of
  index$\nosymbol \leq d$).
\end{corollary}

As in calculus, we have a Cauchy criterion of phantom quick convergence under
dualizability (\Cref{prop:Cauchy-crit-phantom-quick-conv}).

\begin{definition}
  Let $\mathcal{C}$ be a presentable stable $\infty$-category, and $X \of
  (\mathbb{N}, \geq) \rightarrow \mathcal{C}$ a tower in $\mathcal{C}$. We say
  that the tower $X$ is {\tmdfn{phantom Cauchy}} if there exists a natural
  number $m \in \mathbb{N}$, such that for every pair $(j, k) \in
  \mathbb{N}^2$ with $j \geq k$, the induced map
  \begin{equation}
    \tmop{fib} (X^{j + m} \rightarrow X^{k + m}) \longrightarrow \tmop{fib}
    (X^j \rightarrow X^k)
  \end{equation}
  is phantom. In this case, we say that the tower $X$ is phantom Cauchy
  {\tmdfn{of index$\nosymbol \leq m$}}.
\end{definition}

\begin{lemma}
  \label{lem:arrow-fgt-weak-phantom-desc}Let $\mathcal{C}$ be a presentable
  stable $\infty$-category. Then the forgetful functor
  \[ U \of \tmop{Fun} (\Delta^1, \mathcal{C}) \longrightarrow \tmop{Fun} (\{
     0, 1 \}, \mathcal{C}) =\mathcal{C} \times \mathcal{C} \]
  induced by the endpoint inclusion $\{ 0, 1 \} \hookrightarrow \Delta^1$ is
  weakly phantom descendable of index$\nosymbol \leq 2$.
\end{lemma}

\begin{proof}
  The right adjoint to $U$ is given by
  \begin{eqnarray*}
    \mathcal{C} \times \mathcal{C} & \longrightarrow & \tmop{Fun} (\Delta^1,
    \mathcal{C})\\
    (x, y) & \longmapsto & \left( x \oplus y \xrightarrow{\pi_2} y \right)
  \end{eqnarray*}
  which preserves small colimits. For every $(f \of x \rightarrow y) \in
  \tmop{Fun} (\Delta^1, \mathcal{C})$, the unit $\tmop{id} \rightarrow G U$
  evaluated on $f$ is concretely given by the square
  \[
    \begin{tikzcd}[column sep=3.8em, row sep=1.65em]
      x \arrow[r,"{(\tmop{id}_x, f)}"] \arrow[d]
      & x \oplus y \arrow[d] \\
      y \arrow[r,"{\tmop{id}_y}"]
      & y
    \end{tikzcd} .
  \]
  Let $I \assign \tmop{fib} (\tmop{id} \rightarrow G U)$. Then $I f$ is given
  by the map $(\Omega y \rightarrow 0)$, and thus $I^2 f = 0$. The result then
  follows from \Cref{prop:weak-phantom-desc-refl-phantom}.
\end{proof}

\begin{corollary}
  \label{cor:cofib-phantom}Let $\mathcal{C}$ be a presentable stable
  $\infty$-category. Given a composite map
  \[
    \begin{tikzcd}[column sep=2.4em, row sep=1.65em]
      x' \arrow[r,"{f'}"] \arrow[d]
      & y' \arrow[r,"{g'}"] \arrow[d]
      & z' \arrow[d] \\
      x \arrow[r,"{f}"] \arrow[d]
      & y \arrow[r,"{g}"] \arrow[d]
      & z \arrow[d] \\
      x'' \arrow[r,"{f''}"]
      & y'' \arrow[r,"{g''}"]
      & z''
    \end{tikzcd}
  \]
  of vertical fiber sequences, where the maps $f', g', f, g$ are phantom. Then
  the composite map $g'' \circ f''$ is phantom.
\end{corollary}

\begin{proof}
  By
  \Cref{lem:arrow-fgt-weak-phantom-desc,prop:weak-phantom-desc-refl-phantom},
  the composite map
  \[ (x' \rightarrow x) \xrightarrow{(f' \rightarrow f)} (y' \rightarrow y)
     \xrightarrow{(g' \rightarrow g)} (z' \rightarrow z) \]
  in $\tmop{Fun} (\Delta^1, \mathcal{C})$ is phantom. Now the functor
  $\tmop{cofib} \of \tmop{Fun} (\Delta^1, \mathcal{C}) \rightarrow
  \mathcal{C}$ preserves small colimits, thus by
  {\cite[Lem~6.8]{Clausen2025}}, it preserves phantom maps. The result then
  follows.
\end{proof}

\begin{corollary}
  \label{cor:cofib-phantom-nilp-tows}Let $\mathcal{C}$ be a presentable stable
  $\infty$-category, and $(f_n) \of (X^n) \rightarrow (Y^n)$ a map of towers
  in $\mathcal{C}$. Suppose that both towers $(X^n)$ and $(Y^n)$ are phantom
  nilpotent of index$\nosymbol \leq d$. Then the tower $(\tmop{cofib} (f_n))$
  is phantom nilpotent of index$\nosymbol \leq 2 d$.
\end{corollary}

\begin{proof}
  It follows from definitions and \Cref{cor:cofib-phantom}.
\end{proof}

\begin{lemma}
  \label{lem:prod-phantom-maps-phantom}Let $\mathcal{C}$ be a dualizable
  presentable stable $\infty$-category, $I$ a small set, and $(f_i \of x_i
  \rightarrow y_i)_{i \in I}$ a collection of maps in $\mathcal{C}$. Suppose
  that, for every $i \in I$, the map $f_i$ is phantom. Then the map
  \[ \prod_{i \in I} f_i \of \prod_{i \in I} x_i \longrightarrow \prod_{i \in
     I} y_i \]
  is phantom.
\end{lemma}

\begin{proof}
  By {\cite[Ex~6.7]{Clausen2025}}, it suffices to check that, for every
  compact map $K \rightarrow \prod_{i \in I} x_i$, the composite $K
  \rightarrow \prod_i x_i \xrightarrow{\prod_i f_i} \prod_i y_i$ is
  null-homotopic. As each $f_i$ is phantom, the composite map $K \rightarrow
  x_i \xrightarrow{f_i} y_i$ is null-homotopic, and the result follows.
\end{proof}

\begin{corollary}
  \label{cor:lim-pointwise-phantom-tows}Let $\mathcal{C}$ be a dualizable
  presentable stable $\infty$-category, and $(X^n) \xrightarrow{(f_n)} (Y^n)
  \xrightarrow{(g_n)} (Z^n)$ a composite map in the $\infty$-category
  $\tmop{Fun} ((\mathbb{N}, \geq), \mathcal{C})$ of towers in $\mathcal{C}$.
  Suppose that for every $n \in \mathbb{N}$, the maps $f_n$ and $g_n$ are
  phantom. Then the composite map
  \[ \lim_n X^n \xrightarrow{\lim_n f_n} \lim_n Y^n \xrightarrow{\lim_n g_n}
     \lim_n Z^n \]
  is phantom.
\end{corollary}

\begin{proof}
  We form the composite map
  \[
    \begin{tikzcd}[column sep=4.1em, row sep=1.65em]
      \displaystyle \prod_n X^n \arrow[r,"{1 - \tmop{shift}}"] \arrow[d]
      & \displaystyle \prod_n X^n \arrow[r] \arrow[d]
      & \displaystyle \lim_n X^n [1] \arrow[d] \\
      \displaystyle \prod_n Y^n \arrow[r,"{1 - \tmop{shift}}"] \arrow[d]
      & \displaystyle \prod_n Y^n \arrow[r] \arrow[d]
      & \displaystyle \lim_n Y^n [1] \arrow[d] \\
      \displaystyle \prod_n Z^n \arrow[r,"{1 - \tmop{shift}}"]
      & \displaystyle \prod_n Z^n \arrow[r]
      & \displaystyle \lim_n Z^n [1]
    \end{tikzcd}
  \]
  of horizontal fiber sequences. Now the result follows from
  \Cref{lem:prod-phantom-maps-phantom,cor:cofib-phantom}.
\end{proof}

\begin{proposition}
  \label{prop:Cauchy-crit-phantom-quick-conv}Let $\mathcal{C}$ be a
  presentable stable $\infty$-category, and $X \of (\mathbb{N}, \geq)
  \rightarrow \mathcal{C}$ a tower in $\mathcal{C}$.
  \begin{itemize}
    \item Suppose that the tower $X$ converges phantom quickly (of
    index$\nosymbol \leq n$). Then the tower $X$ is phantom Cauchy (of
    index$\nosymbol \leq 2 n$).
    
    \item Conversely, suppose that the presentable stable $\infty$-category
    $\mathcal{C}$ is dualizable, and that the tower $X$ is phantom Cauchy (of
    index$\nosymbol \leq m$). Then the tower $X$ converges phantom quickly (of
    index$\nosymbol \leq 2 m$).
  \end{itemize}
\end{proposition}

\begin{proof}
  We first suppose that the tower $X$ converges phantom quickly, and let
  $X^{\infty} \assign \lim_m X^m$ and $Y^s \assign \tmop{cofib} (X^{\infty}
  \rightarrow X^s)$ for every $s \in (\mathbb{N}, \geq)$. Then for every pair
  $(j, k) \in \mathbb{N}^2$ with $j \geq k$, by
  \Cref{cor:cofib-phantom-nilp-tows}, the tower $\tmop{fib} \left( Y^{j +
  \mathord{\ast}} \rightarrow Y^{k + \mathord{\ast}} \right)$ is phantom
  nilpotent of index$\nosymbol \leq 2 n$, and the result follows.
  
  Conversely, suppose that the presentable stable $\infty$-category
  $\mathcal{C}$ is dualizable, and for every pair $(j, k) \in \mathbb{N}^2$
  with $j \geq k$, the map
  \[ \tmop{fib} (X^{j + m} \rightarrow X^{k + m}) \longrightarrow \tmop{fib}
     (X^j \rightarrow X^k) \]
  is phantom. We fix $k \in \mathbb{N}$, and take limit over $j \rightarrow
  \infty$, by \Cref{cor:lim-pointwise-phantom-tows}, we see that the map
  \[ \tmop{fib} (X^{\infty} \rightarrow X^{k + 2 m}) \longrightarrow
     \tmop{fib} (X^{\infty} \rightarrow X^k) \]
  is phantom, and by definition, the tower $X$ converges phantom quickly.
\end{proof}

Now we deduce the reflection property of weakly phantom descendable functors
between dualizable categories.

\begin{proposition}
  \label{prop:weak-phantom-desc-funs-refl-phantom-quick-conv-tows}Let $F \of
  \mathcal{C} \rightarrow \mathcal{D}$ be a colimit-preserving functor of
  presentable stable $\infty$-categories which is strongly continuous in the
  sense that its right adjoint $G$ preserves small colimits. Let $X \of
  (\mathbb{N}, \geq) \rightarrow \mathcal{C}$ be a tower in $\mathcal{C}$.
  Suppose that the functor $F$ is weakly phantom descendable (of
  index$\nosymbol \leq \alpha$), and that the presentable stable
  $\infty$-category $\mathcal{C}$ is dualizable.
  \begin{enumerate}
    \item \label{item:FX-phantom-quick-conv}Suppose that the tower $F X \of
    (\mathbb{N}, \geq) \xrightarrow{X} \mathcal{C} \xrightarrow{F}
    \mathcal{D}$ in $\mathcal{D}$ converges phantom quickly (of
    index$\nosymbol \leq \beta$). Then the tower $X$ in $\mathcal{C}$
    converges phantom quickly (of index$\nosymbol \leq 4 \alpha \beta$).
    
    \item Under the assumption of \ref{item:FX-phantom-quick-conv}, if we
    assume that the presentable stable $\infty$-category $\mathcal{D}$ is
    dualizable, then the functor $F$ carries the limit of the tower $X$ in
    $\mathcal{C}$ to the limit of the tower $F X$ in $\mathcal{D}$.
  \end{enumerate}
\end{proposition}

\begin{proof}
  
  \begin{enumerate}
    \item Since the tower $F X$ converges phantom quickly of index$\nosymbol
    \leq \beta$, by \Cref{prop:Cauchy-crit-phantom-quick-conv} (here we do not
    need dualizability of $\mathcal{D}$), it is phantom Cauchy of
    index$\nosymbol \leq 2 \beta$. It then follows from
    \Cref{prop:weak-phantom-desc-refl-phantom} that the tower $X$ is phantom
    Cauchy of index$\nosymbol \leq 2 \alpha \beta$, and again by
    \Cref{prop:Cauchy-crit-phantom-quick-conv} and dualizability of
    $\mathcal{C}$, we see that the tower $X$ converges phantom quickly of
    index$\nosymbol \leq 4 \alpha \beta$.
    
    \item We extend $X$ to an augmented tower $\tilde{X} \of (\mathbb{N} \cup
    \{ \infty \}, \geq) \rightarrow \mathcal{C}$ by setting $X^{\infty}
    \assign \lim_n X^n$. Then the result follows from
    \Cref{cor:aug-phantom-lim} applied to the augmented tower $F \tilde{X}$
    and dualizability of $\mathcal{D}$.
  \end{enumerate}
\end{proof}

The comonadicity is then a consequence of this reflection property:

\begin{theorem}
  \label{thm:weak-phantom-desc-comonad}Let $F \of \mathcal{C} \rightarrow
  \mathcal{D}$ be a colimit-preserving functor of dualizable presentable
  stable $\infty$-categories which is strongly continuous in the sense that
  its right adjoint $G$ preserves small colimits. Suppose that the functor $F$
  is weakly phantom descendable. Then the functor $F$ is comonadic.
\end{theorem}

\begin{proof}
  By Barr--Beck(--Lurie) theorem {\cite[Thm~4.7.3.5]{Lurie2017}}, it suffices
  to see that
  \begin{enumerate}
    \item the functor $F$ is conservative; and
    
    \item the functor $F$ preserves totalizations in $\mathcal{C}$ which admit
    a splitting after applying $F$.
  \end{enumerate}
  The first is established in \Cref{prop:weak-phantom-desc-conserv}. Now we
  pick a cosimplicial object $X^{\bullet} \of \tmmathbf{\Delta} \rightarrow
  \mathcal{C}$ in $\mathcal{C}$ such that the cosimplicial object $F
  X^{\bullet} \of \tmmathbf{\Delta} \rightarrow \mathcal{D}$ admits a
  splitting. Then the $\tmop{Tot}$-tower
  \[ F \tmop{Tot}^{\ast} (X) = \tmop{Tot}^{\ast} (F X) \]
  converges quickly of index$\nosymbol \leq 1$ by
  \Cref{ex:split-tower-quick-conv}. The result then follows from
  \Cref{prop:weak-phantom-desc-funs-refl-phantom-quick-conv-tows}.
\end{proof}

\begin{example}
  \label{ex:weak-phantom-desc-E-infty-rings}Let $R \rightarrow S$ be a weakly
  phantom descendable map of $\mathbb{E}_{\infty}$-rings. Then by
  \Cref{thm:weak-phantom-desc-comonad} and {\cite[Lem~D.3.5.7]{Lurie2018}},
  the canonical symmetric monoidal functor
  \[ D (R) \longrightarrow \lim_{[n] \in \tmmathbf{\Delta}} D
     (S^{\otimes_R^{\mathbb{L}} (n + 1)}) \]
  is an equivalence. In particular, for every $R$-module $M$, the canonical
  map
  \[ M \longrightarrow \lim_{[n] \in \tmmathbf{\Delta}} M
     \otimes_R^{\mathbb{L}} S^{\otimes_R^{\mathbb{L}} (n + 1)} \]
  is an equivalence.
\end{example}

It turns out that, for maps $R \rightarrow S$ of connective
$\mathbb{E}_{\infty}$-rings, the weak phantom descendability on $\pi_0$
suffices for Adams completeness for bounded-below modules. However, descent of
objects on the nose is false in this situation. Indeed, as explained in
{\cite[Rem~2.20]{Chough2025}}, the base change along $\mathbb{Q} [u]
\rightarrow \mathbb{Q}$ is not conservative, where $\deg u = 2$. However,
there is a descent of bounded-below objects for weakly phantom descendable
maps in this setup. We first extend Chough's result on the reflection of
eventual connectivity {\cite[Prop~2.13(ii)]{Chough2025}} to weakly phantom
descendable maps of connective $\mathbb{E}_{\infty}$-rings\footnote{The ``if''
direction of {\cite[Prop~2.13(i)]{Chough2025}} needs to be weakened as in
\Cref{lem:weak-phantom-desc-refl-connectivity}. For example, let $k$ be an
algebraically closed field. The two standard opens of the blowup $\tmop{Bl}_0
(\mathbb{A}_k^2)$ give an $h$-cover
\[ A \assign k [x, y] \rightarrow k [x, y, y / x] \times k [x, y, x / y]
   \backassign B. \]
The $A$-module $A_{xy} / (A_x + A_y)$ becomes $1$-connective after derived
base change along $A \rightarrow B$.}.

\begin{lemma}
  \label{lem:weak-phantom-desc-refl-connectivity}Let $R \rightarrow S$ be a
  weakly phantom descendable map of connective $\mathbb{E}_{\infty}$-rings of
  index$\nosymbol \leq d$ for $d \in \mathbb{N}_{> 0}$, and $M \in D (R)$ an
  $R$-module. Suppose that the $S$-module $M \otimes_R^{\mathbb{L}} S$ is
  $\beta$-connective. Then the $R$-module $M$ is $(\beta - d + 1)$-connective.
\end{lemma}

\begin{proof}
  Let $I \assign \tmop{fib} (R \rightarrow S)$. Since both $R$ and $S$ are
  connective, the $R$-module $I$ is $(- 1)$-connective. By
  \Cref{prop:adic-weak-phantom-desc}, the map $M \otimes_R^{\mathbb{L}}
  I^{\otimes_R^{\mathbb{L}} d} \rightarrow M$ in $D (R)$ is phantom, and thus
  it is zero on homotopy groups (by taking the test functors to be shifts of
  the forgetful functor $D (R) \rightarrow \tmop{Sp}$). As the sequence
  \[ \pi_n (M \otimes_R^{\mathbb{L}} I^{\otimes_R^{\mathbb{L}} d})
     \longrightarrow \pi_n (M) \longrightarrow \pi_n (M \otimes_R^{\mathbb{L}}
     (R / I^{\otimes_R^{\mathbb{L}} d})) \]
  is exact, where $R / I^{\otimes_R^{\mathbb{L}} d}$ denotes $\tmop{cofib}
  (I^{\otimes_R^{\mathbb{L}} d} \rightarrow R)$, it follows that the map
  $\pi_n (M) \rightarrow \pi_n (M \otimes_R^{\mathbb{L}} (R /
  I^{\otimes_R^{\mathbb{L}} d}))$ is injective. Therefore it suffices to show
  that the $R$-module $M \otimes_R^{\mathbb{L}} (R / I^{\otimes_R^{\mathbb{L}}
  d})$ is $(\beta - d + 1)$-connective.
  
  We endow the $R$-module $M$ with a decreasing filtration $\tmop{Fil}_I^j M
  \assign M \otimes_R^{\mathbb{L}} I^{\otimes_R^{\mathbb{L}} j}$, and then the
  $R$-module in question is $\tmop{Fil}_I^0 M / \tmop{Fil}_I^d M$, which is a
  finite extension of
  \[ \tmop{gr}_I^j M = M \otimes_R^{\mathbb{L}} S \otimes_R^{\mathbb{L}}
     I^{\otimes_R^{\mathbb{L}} j} \]
  which is $(\beta - j)$-connective for $j = 0, 1, \ldots, d - 1$. The result
  then follows.
\end{proof}

Combining
\Cref{lem:weak-phantom-desc-refl-connectivity,ex:weak-phantom-desc-E-infty-rings},
we get

\begin{corollary}
  \label{cor:weak-phantom-desc-bnd-below-desc}Let $R \rightarrow S$ be a
  weakly phantom descendable map of connective $\mathbb{E}_{\infty}$-rings.
  Then the canonical symmetric monoidal functor
  \[ D_{\gg - \infty} (R) \longrightarrow \lim_{[n] \in \tmmathbf{\Delta}}
     D_{\gg - \infty} (S^{\otimes_R^{\mathbb{L}} (n + 1)}) \]
  is an equivalence, where $D_{\gg - \infty}$ is the symmetric monoidal
  $\infty$-category of bounded below modules.
\end{corollary}

Now we adopt the argument in {\cite[§3]{Chough2025}} (which follows the
strategy in {\cite{HalpernLeistner2023}}) to prove
\Cref{thm:pi-0-weakly-phantom-desc}, a generalization of
\Cref{cor:weak-phantom-desc-bnd-below-desc}.

\begin{lemma}
  \label{lem:weak-desc-pi-0-bnd-src}Let $f \of R \rightarrow S$ be a map of
  connective $\mathbb{E}_{\infty}$-rings. Suppose that the map $\pi_0 (f)$ is
  weakly phantom descendable of index$\nosymbol \leq d$, and $\pi_n (R) = 0$
  for $n \geq \alpha$, where $(\alpha, d) \in \mathbb{N}_{> 0}^2$. Then the
  map $f$ is weakly phantom descendable of index$\nosymbol \leq \alpha d$.
\end{lemma}

\begin{proof}
  We invoke \Cref{prop:weak-phantom-desc-refl-phantom} to check this. Let
  $M^{\alpha d} \rightarrow \cdots \rightarrow M^0$ be a finite sequence in $D
  (R)$ such that the base-changed sequence
  \[ M^{\alpha d} \otimes_R^{\mathbb{L}} S \longrightarrow \cdots
     \longrightarrow M^0 \otimes_R^{\mathbb{L}} S \]
  consists of phantom maps in $D (S)$. After further base change to $\pi_0
  (S)$, we see that the base-changed sequence
  \[ M^{\alpha d} \otimes_R^{\mathbb{L}} \pi_0 (S) \longrightarrow \cdots
     \longrightarrow M^0 \otimes_R^{\mathbb{L}} \pi_0 (S) \]
  consists of phantom maps in $D (\pi_0 (S))$. Now by
  \Cref{prop:weak-phantom-desc-refl-phantom} and the weak phantom
  descendability of $\pi_0 (f)$, we see that the base-changed sequence
  \[ M^{\alpha d} \otimes_R^{\mathbb{L}} \pi_0 (R) \longrightarrow M^{(\alpha
     - 1) d} \otimes_R^{\mathbb{L}} \pi_0 (R) \longrightarrow \cdots
     \longrightarrow M^0 \otimes_R^{\mathbb{L}} \pi_0 (R) \]
  consists of phantom maps in $D (\pi_0 (R))$. Since the map $R \rightarrow
  \pi_0 (R)$ is descendable of index$\nosymbol \leq \alpha$, it is weakly
  phantom descendable of index$\nosymbol \leq \alpha$. By
  \Cref{prop:weak-phantom-desc-refl-phantom}, we see that the map $M^{\alpha
  d} \rightarrow M^0$ is phantom, and the result then follows from another
  application of \Cref{prop:weak-phantom-desc-refl-phantom}.
\end{proof}

\begin{theorem}
  \label{thm:pi-0-weakly-phantom-desc}Let $R \rightarrow S$ be a map of
  connective $\mathbb{E}_{\infty}$-rings such that the induced map $\pi_0 (R)
  \rightarrow \pi_0 (S)$ is weakly phantom descendable. Then the canonical
  symmetric monoidal functor
  \[ D_{\gg - \infty} (R) \longrightarrow \lim_{[n] \in \tmmathbf{\Delta}}
     D_{\gg - \infty} (S^{\otimes_R^{\mathbb{L}} (n + 1)}) \]
  is an equivalence, where $D_{\gg - \infty}$ is the symmetric monoidal
  $\infty$-category of bounded below modules.
\end{theorem}

\begin{proof}
  We examine the commutative diagram
  \[
    \begin{tikzcd}[column sep=2.8em, row sep=1.65em]
      \displaystyle D_{\gg - \infty} (R) \arrow[r] \arrow[d]
      & \displaystyle \lim_{[n] \in \tmmathbf{\Delta}} D_{\gg - \infty} (S^{\otimes_R^{\mathbb{L}} (n + 1)}) \arrow[d] \\
      \displaystyle \lim_{m \rightarrow \infty} D_{\gg - \infty} (\tau_{\leq m} R) \arrow[r]
      & \displaystyle \lim_{[n] \in \tmmathbf{\Delta}} \lim_{m \rightarrow \infty} D_{\gg - \infty} (\tau_{\leq m} R \otimes_R^{\mathbb{L}} S^{\otimes_R^{\mathbb{L}} (n + 1)})
    \end{tikzcd} .
  \]
  By {\cite[Cor~3.5]{Chough2025}}\footnote{The key observation to deduce
  {\cite[Cor~3.5]{Chough2025}} from {\cite[Lem~3.3]{Chough2025}} is that every
  system $(M_m)$ of {\tmem{pointwise}} bounded below $B \otimes_A^{\mathbb{L}}
  \tau_{\leq m} A$-modules with compatibility $M_{m + 1} \otimes_{\tau_{\leq m
  + 1} A}^{\mathbb{L}} \tau_{\leq m} A \simeq M_m$ is {\tmem{uniformly}}
  bounded below, since base change along $\tau_{\leq m + 1} A \rightarrow
  \tau_{\leq m} A$ reflects $d$-connectivity for every $d \in \mathbb{Z}$.},
  both vertical functors are equivalences. The bottom horizontal functor is an
  equivalence by
  \Cref{cor:weak-phantom-desc-bnd-below-desc,lem:weak-desc-pi-0-bnd-src} and
  categorical Fubini's theorem, thus the top horizontal functor is an
  equivalence as well.
\end{proof}

\begin{remark}
  Let $R \rightarrow S$ be a map of connective $\mathbb{E}_{\infty}$-rings
  such that the induced map $\pi_0 (R) \rightarrow \pi_0 (S)$ is surjective
  and weakly phantom descendable. Then by
  \Cref{ex:weak-phantom-desc-conn-rings}, the kernel of the surjective map
  $\pi_0 (R) \rightarrow \pi_0 (S)$ is a nilpotent $\pi_0 (R)$-ideal, and thus
  the map $\pi_0 (R) \rightarrow \pi_0 (S)$ is actually descendable. In this
  case, the conclusion of \Cref{thm:pi-0-weakly-phantom-desc} follows by the
  argument in {\cite[§3.7]{Chough2025}}, using descendability of $\pi_0 (R)
  \rightarrow \pi_0 (S)$ in place of the $h$-cover hypothesis,
  cf.~{\cite[Thm~1.11 \& Rem~3.9]{Chough2025}}. However, when $\pi_0 (R)
  \rightarrow \pi_0 (S)$ is not surjective,
  \Cref{thm:pi-0-weakly-phantom-desc} is strictly stronger: it incorporates
  faithfully flat maps which are not descendable.
\end{remark}

As explained in the beginning of this section, the full faithfulness of the
functor in \Cref{thm:pi-0-weakly-phantom-desc} gives rise to Adams
completeness for bounded below modules.

\begin{corollary}
  \label{cor:pi-0-weakly-phantom-desc-adams-cpl}Let $R \rightarrow S$ be a map
  of connective $\mathbb{E}_{\infty}$-rings such that the induced map $\pi_0
  (R) \rightarrow \pi_0 (S)$ is weakly phantom descendable. Then for every
  bounded below $R$-module $M$, the canonical map
  \[ M \longrightarrow \lim_{[n] \in \tmmathbf{\Delta}} M
     \otimes_R^{\mathbb{L}} S^{\otimes_R^{\mathbb{L}} (n + 1)} \]
  is an equivalence.
\end{corollary}

\begin{remark}
  Let $R \rightarrow S$ be a map of animated rings such that the induced map
  $\pi_0 (R) \rightarrow \pi_0 (S)$ is surjective and weakly phantom
  descendable. Then by \Cref{ex:weak-phantom-desc-conn-rings}, the kernel of
  the surjective map $\pi_0 (R) \rightarrow \pi_0 (S)$ is a nilpotent $\pi_0
  (R)$-ideal. In this case, as established in {\cite[§4]{Rienks2024}}, the
  map $R \rightarrow S$ is derived adic complete. Now by
  {\cite[Prop~4.1.1~\&~4.1.6]{Bhatt2026}}, it is Adams complete (for the
  $R$-module $R$) as well. That is to say,
  \Cref{cor:pi-0-weakly-phantom-desc-adams-cpl} is a generalization of Wouter
  {\tmname{Rienks}}' result to non-surjective maps of connective
  $\mathbb{E}_{\infty}$-rings.
\end{remark}

As a consequence, we get a weakly phantom descent for cotangent complex, a
generalization of {\cite[Thm~3.1]{Bhatt2018}} which incorporates the fpqc case
and nilpotent thickenings.

\begin{corollary}
  \label{cor:cot-cplx-weak-phantom-desc}Let $k$ be an
  $\mathbb{E}_{\infty}$-ring, and $f \of R \rightarrow S$ a map of
  $\mathbb{E}_{\infty}$-$k$-algebras such that either
  \begin{itemize}
    \item the map $f$ is weakly phantom descendable; or
    
    \item the $\mathbb{E}_{\infty}$-rings $k$, $R$, and $S$ are connective,
    and the induced map $\pi_0 (f) \of \pi_0 (R) \rightarrow \pi_0 (S)$ is
    weakly phantom descendable.
  \end{itemize}
  Then the $\mathbb{E}_{\infty}$-cotangent complex $L_{(-) /
  k}^{\mathbb{E}_{\infty}}$ satisfies descent for the map $f$, i.e. the
  canonical map
  \[ L_{R / k}^{\mathbb{E}_{\infty}} \longrightarrow \lim_{[n] \in
     \tmmathbf{\Delta}} L_{S^{\otimes_R^{\mathbb{L}} (n + 1)} /
     k}^{\mathbb{E}_{\infty}} \]
  is an equivalence. The same statement is true if we replace
  ``$\mathbb{E}_{\infty}$'' by ``derived'' everywhere, and in this case, for
  every $i \in \mathbb{N}$, the canonical map
  \[ \bigwedgestar_R^i L_{R / k} \longrightarrow \lim_{[n] \in
     \tmmathbf{\Delta}}  \bigwedgestar_{S^{\otimes_R^{\mathbb{L}} (n + 1)}}^i
     L_{S^{\otimes_R^{\mathbb{L}} (n + 1)} / k} \]
  is an equivalence as well.
\end{corollary}

Here we present an argument via cosimplicial homotopy. Alternatively, one can
adapt the proof of {\cite[Prop~2.51]{Koshikawa2025}}, combined with
\Cref{ex:weak-phantom-desc-E-infty-rings} or
\Cref{cor:pi-0-weakly-phantom-desc-adams-cpl}.

\begin{proof}
  We follow {\cite[Rem~2.8]{Bhatt2012}}. Indeed, we have an augmented
  cosimplicial transitivity sequence
  \[ L^{\mathbb{E}_{\infty}}_{R / k} \otimes_R^{\mathbb{L}}
     S^{\otimes_R^{\mathbb{L}} (\bullet + 1)} \longrightarrow
     L^{\mathbb{E}_{\infty}}_{S^{\otimes_R^{\mathbb{L}} (\bullet + 1)} / k}
     \longrightarrow L^{\mathbb{E}_{\infty}}_{S^{\otimes_R^{\mathbb{L}}
     (\bullet + 1)} / R} \]
  of cosimplicial $S^{\otimes_R^{\mathbb{L}} (\bullet + 1)}$-modules. By
  assumption, it suffices to see that
  \begin{equation}
    \lim_{[n] \in \tmmathbf{\Delta}} L_{S^{\otimes_R^{\mathbb{L}} (n + 1)} /
    R}^{\mathbb{E}_{\infty}} \label{eq:cot-cplx-Cech-conerve}
  \end{equation}
  is contractible.
  
  By the Künneth formula for the cotangent complex, the functor
  \begin{eqnarray*}
    \tmop{CAlg}_R & \longrightarrow & \tmop{Mod} (D (R))\\
    A & \longmapsto & (A, L_{A / R}^{\mathbb{E}_{\infty}})
  \end{eqnarray*}
  preserves finite coproducts, where $\tmop{Mod} (D (R))$ denotes the
  $\infty$-category of pairs $(A, M)$ consisting of an
  $\mathbb{E}_{\infty}$-$R$-algebra $A$ and an $A$-module $M$,
  cf.~{\cite[Def~4.5.1.1 \& Cor~4.5.1.6]{Lurie2017}}. In particular, it
  carries a Čech conerve in $\tmop{CAlg}_R$ to a Čech conerve in $\tmop{Mod}
  (D (R))$.
  
  Now we consider two endomorphisms of $(S, L_{S / R}^{\mathbb{E}_{\infty}})$
  in $\tmop{Mod} (D (R))$, given by $\left( \tmop{id}_S, \tmop{id}_{L_{S /
  R}^{\mathbb{E}_{\infty}}} \right)$ and $(\tmop{id}_S, 0)$. By
  {\cite[Lem~4.91]{Mao2021}}, these two endomorphisms induce cosimplicially
  homotopic maps on the Čech conerve of $(S, L_{S /
  R}^{\mathbb{E}_{\infty}})$ in $\tmop{Mod} (D (R))$. The second map factors
  through the Čech conerve of $(S, 0)$ in $\tmop{Mod} (D (R))$. Composing
  with the forgetful functor
  \begin{eqnarray*}
    \tmop{Mod} & \longrightarrow & D (R)\\
    (A, M) & \longmapsto & M,
  \end{eqnarray*}
  we get a cosimplicial homotopy from $\tmop{id}_{L_{S^{\otimes_R^{\mathbb{L}}
  (\bullet + 1)} / R}^{\mathbb{E}_{\infty}}}$ to $0$, therefore
  \eqref{eq:cot-cplx-Cech-conerve} is contractible.
  
  The proof adapts to the derived setting as well. For wedge products, as in
  {\cite[Thm~3.1]{Bhatt2018}}, for every derived $R$-algebra $A$, the exterior
  product $\bigwedgestar_A^i L_{A / k}$ admits a functorial finite filtration
  with associated graded pieces given by
  \[ F_{i, j} (A) \assign \left( \bigwedgestar_R^{i - j} L_{R / k} \right)
     \otimes_R^{\mathbb{L}} \bigwedgestar_A^j L_{A / R} \]
  for $0 \leq j \leq i$. It suffices to show that the canonical map
  \[ F_{i, j} (R) \longrightarrow \lim_{[n] \in \tmmathbf{\Delta}} F_{i, j}
     (S^{\otimes_R^{\mathbb{L}} (n + 1)}) \]
  is an equivalence.
  \begin{itemize}
    \item When $j = 0$, it is a corollary of
    \Cref{ex:weak-phantom-desc-E-infty-rings} in the case that $f$ is weakly
    phantom descendable, and it is a consequence of
    \Cref{cor:pi-0-weakly-phantom-desc-adams-cpl} in the case that $\pi_0 (f)$
    is weakly phantom descendable under connectivity of $k$ and $R$ and $S$.
    
    \item When $j > 0$, the source $F_{i, j} (R)$ is contractible as $L_{R /
    R} = 0$, thus it remains to see that the target is zero as well. The
    functor $F_{i, j}$ is the composite functor
    \[ \begin{array}{rcccl}
         \tmop{DAlg}_R & \xrightarrow{\delta} & \tmop{DAlgMod}_R &
         \xrightarrow{G_{i, j}} & D (R)\\
         A & \longmapsto & (A, L_{A / R}) &  & \\
         &  & (A, M) & \longmapsto & \left( \bigwedgestar_R^{i - j} L_{R / k}
         \right) \otimes_R^{\mathbb{L}} \bigwedgestar_A^j M
       \end{array} \]
    As before, the first functor carries Čech conerves to Čech conerves. By
    {\cite[Lem~4.91]{Mao2021}}, the two endomorphisms $(\tmop{id}_S,
    \tmop{id}_{L_{S / R}})$ and $(\tmop{id}_S, 0)$ induce an homotopy on
    $\tmop{id}_{\delta (S^{\otimes_R^{\mathbb{L}} (\bullet + 1)})}$ and
    another cosimplicial endomorphism of $\delta (S^{\otimes_R^{\mathbb{L}}
    (\bullet + 1)})$. The later cosimplicial endomorphism factors through the
    Čech conerve of $(S, 0)$ in $\tmop{DAlgMod}_R$, which is sent to zero by
    the functor $G_{i, j}$ as $j > 0$. It then follows from
    {\cite[Lem~4.80]{Mao2021}} that the totalization of the cosimplicial
    object $F_{i, j} (S^{\otimes_R^{\mathbb{L}} (\bullet + 1)})$ is
    contractible.
  \end{itemize}
\end{proof}

\